\documentclass[11pt]{amsart}

\usepackage{subcaption}

\usepackage[margin=1.25in,
           top=1.25in,
           bottom=1.25in]{geometry}
\usepackage{amssymb}
\usepackage{amscd}
\usepackage{mathtools}
\usepackage[all]{xy}
\usepackage{bbm}
\usepackage{mathrsfs}
\usepackage{enumerate}
\usepackage{tikz}
\usepackage{stmaryrd}
\usepackage{etoolbox}
\usepackage{array}
\usepackage{hyperref}
\usepackage{float}

\newcommand{\M}{\mathbf{M}}

\newcommand{\N}{\mathbb{N}}

\newcommand{\R}{\mathbb{R}}

\newcommand{\eps}{\varepsilon}

\newcommand{\del}{\nabla}

\newcommand{\bd}{\partial}
\newcommand{\cl}{\overline}

\newcommand{\la}{\langle}
\newcommand{\ra}{\rangle}

\newcommand{\supp}{\operatorname{supp}}

\newcommand{\vf}{\mathcal V\mathcal F}

\newcommand{\grad}{\del}
\newcommand{\vol}{\operatorname{Vol}}

\newcommand{\area}{\operatorname{Area}}

\newcommand{\ric}{\operatorname{Ric}}
\newcommand{\lip}{\operatorname{Lip}}

\theoremstyle{plain}
\newtheorem{theorem}{Theorem}[section]

\newtheorem{prop}[theorem]{Proposition}
\newtheorem{lem}[theorem]{Lemma}

\renewcommand{\ll}{\llbracket}
\newcommand{\rr}{\rrbracket}

\theoremstyle{definition}
\newtheorem{defn}[theorem]{Definition}
\newtheorem{rem}[theorem]{Remark}
\newtheorem{question}[theorem]{Question}

\numberwithin{equation}{section}

\begin{document}

\title[Scalar Curvature under Intrinsic Flat Convergence]{Scalar Curvature Lower Bounds under Intrinsic Flat Convergence} 

\author{Liam Mazurowski}
\address{Department of Mathematics, Southern Connecticut State University, New Haven, CT 06515}
\email{mazurowskil1@southernct.edu}

\author{Xuan Yao}
\address{Department of Mathematics, University of Chicago, Chicago, IL 60637}
\email{dorisxyao@uchicago.edu}

\begin{abstract}
Assume that $(M_k,g_k)$ is a sequence of smooth, closed, oriented 3-dimensional manifolds which is converging in the volume preserving intrinsic flat sense to a smooth, closed, oriented 3-dimensional manifold $(M,g)$.  We prove that if each $M_k$ has non-negative scalar curvature then so does $M$. 
\end{abstract}

\maketitle

\section{Introduction} 

It is an important problem to understand the behavior of manifolds with scalar curvature bounded below. It is known that such manifolds can exhibit tunnels \cite{GromovLawson1980,Sweeney2024}, splines, and drawstrings \cite{kazaras2023drawstrings,LNN2023}. This makes Gromov-Hausdorff convergence ill-suited to studying such manifolds. Sormani and Wenger \cite{sormani2011intrinsic} developed the theory of intrinsic flat convergence, which allows for splines to disappear in the limit.  It has lead to many nice stability results \cite{Allen2021ConformalTori,AllenBrydenKazaras2025,CabreraPachecoKettererPerales2020,HirschZhang2024,LeeSormani2014,StufflebeamSweeney2025}.,  and it is the framework for several important conjectures about manifolds with scalar curvature bounded below \cite{sormani2023conjectures}. It is now known that intrinsic flat limits may behave poorly when volume is lost in the limit \cite{krandel2024smooth}. Nevertheless, it is still hoped that volume preserving intrinsic flat limits exhibit nice behavior. 

In this paper, we prove that scalar curvature lower bounds are preserved by volume preserving intrinsic flat convergence to a smooth limit in dimension three. The study of scalar curvature lower bounds under weak forms of convergence originated with Gromov \cite{gromov2014dirac,gromov2019four}, who proved that scalar curvature lower bounds persist under $C^0$ convergence of smooth metrics to a smooth limit. Bamler \cite{bamler2016ricci} gave a another proof of this result using Ricci flow, and the authors have recently found proofs using harmonic functions \cite{mazurowski2026quantification} and $\mu$-bubbles \cite{mazurowski2026scalar} in dimension three. Gromov's theorem suggests that it is meaningful to study scalar curvature lower bounds in low regularity and under weak forms of convergence. 
In particular, it leads to the following interesting question. 

\begin{question}
Assume that smooth three manifolds $(M_k,g_k)$ converge in some sense to a smooth three manifold $(M,g)$.  Assume that each manifold $M_k$ has non-negative scalar curvature. For which notions of convergence is $M$ guaranteed to have non-negative scalar curvature? 
\end{question}

It is known that measured Gromov-Hausdorff convergence does not suffice \cite{gromov2019four}.  Neither does uniform convergence of the distance functions \cite{lee2026metric} nor does intrinsic flat convergence where volume is lost in the limit  \cite{gromov2019four,krandel2024smooth}. On the hand, convergence in measure together with uniform bi-Lipschitz bounds is enough \cite{mazurowski2026measure}. 

In previous work, the authors showed that volume-above-distance-below (VADB) convergence \cite{mazurowski2026scalar} preserves scalar curvature lower bounds.  
VADB convergence was originally defined by Allen-Perales-Sormani \cite{allen2024volume}, and has since proven a very useful tool for obtaining volume preserving intrinsic flat ($\vf$) convergence; see \cite{allen2025volume,AllenPerales2025,cabrera2023intrinsic,cabrera2020stability,huang2022intrinsic}. Moreover, VADB convergence is a useful testing ground for probing the properties of $\vf$ convergence, and one generally expects that results true for VADB convergence will remain true for $\vf$ convergence. In this paper, we show that indeed our previous work showing scalar curvature lower bounds persist under VADB convergence  extends to $\vf$ convergence.   

\begin{theorem}
\label{theorem-main} 
Assume that $(M_k,g_k)$ is a sequence of smooth, closed, oriented 3-dimensional manifolds which is converging in the volume preserving intrinsic flat sense to a smooth, closed, oriented 3-dimensional manifold $(M,g)$.  If each $M_k$ has non-negative scalar curvature then so does $M$. 
\end{theorem}

\begin{rem}
    It will be clear from the proof that Theorem \ref{theorem-main} can be localized in the following sense.  Suppose that smooth, closed, oriented 3-manifolds $(M_k,g_k)$ converge in the volume preserving intrinsic flat sense to an integral current space $(X,d,T)$. If the scalar curvature of each $M_k$ is non-negative, then the scalar curvature of $X$ must be non-negative at any smooth point. 
In this regard, it is interesting to consider the drawstring examples of Kazaras-Xu \cite{kazaras2023drawstrings}.  These are pulled-string metric spaces that arise as $\vf$ limits of smooth 3-manifolds with almost non-negative scalar curvature. They have non-smooth points at which the ``volume of balls'' definition of non-negative scalar curvature fails.  Nevertheless, these metrics are flat at every smooth point, which is consistent with the remark. 
\end{rem}

\subsection{Outline of the proof}
We outline the proof of our main result as follows. The geometric strategy of the proof is almost identical to our previous argument about the VADB convergence: assuming the scalar curvature lower bound is not preserved at some point $p$ of $M$, we first construct a $\mu$-bubble functional in a small annular region $A$ about $p$, such that a selected small geodesic sphere centered at $p$ is the unique stable $\mu$-bubble. Then we transfer the prescription function $h$ of the $\mu$-bubble to the converging sequence $M_k$ to obtain prescription functions $h_k$ and minimize the corresponding $\mu$-bubble functionals. Finally, we show that the $\mu$-bubbles in $M_k$ converge to the $\mu$-bubble in $M$. This allows us to compare the stability inequalities, and this leads to the contradiction.

In Section \ref{sec: mu-bubble}, we set up the $\mu$-bubble functional in $M$ and prove the uniqueness of the $\mu$-bubble for the model problem. Importantly, $\mathcal VF$ convergence allows one to select $A$ so that there are annuli $A_k$ in $M_k$ that converge $\vf$ to $A$ and such that the mass of almost every  slice also converges. This is needed later to obtain convergence of the $\mu$-bubbles on $M_k$ to the model solution.

In the setting of $\vf$ convergence setting, there are some technical obstructions not present in the VADB case, especially with regard to constructing the $\mu$-bubble prescprition function $h_k$ on $M_k$. Namely, in the VADB setting one has 1-Lipschitz maps $\pi_k \colon M_k\to M$ and one can simply set $h_k = h\circ \pi_k$.  Here one does not have such maps and so a new idea is needed to construct $h_k$. 
The key ingredient in our argument is Lipschitz extension. Lipschitz extension is an important tool that has already had several applications in the study of intrinsic flat convergence.  We refer to Portegies \cite{Portegies2015}, Jauregui-Lee \cite{JaureguiLee2021}, and Jauregui-Perales-Portegies \cite{JaureguiPeralesPortegies2025} for applications to the semicontinuity of eigenvalues, ADM mass, and capacity, respectively, under intrinsic flat convergence. 

In Section \ref{sec: Lip} we use Lipschitz extension to build $\mu$-bubble prescription functions $h_k$ on $M_k$. Since $M_k\to M$ in the $\vf$ sense, by \cite{sormani2011intrinsic}, there is a complete separable metric space $Z$ such that $M_k$ are isometric embedded in $Z$ and converge in the $\vf$ sense. We divide the annular region $A$ of $M$ into three pieces: a middle region, a neighborhood of $\partial_+A$ where $h\to \infty$, and  a neighborhood of $\partial_{-}A$ where $h$ goes to $-\infty$. We use a partition of unity to break the extension problem for $h$ into three extension problems on these pieces. Since $h$ is bounded and Lipschitz on the middle region of $A$, the Lipschitz extension theory immediately supplies a Lipschitz extension to $Z$. On the two boundary regions $h$ blows up and hence is not Lipschitz. However, since our $\mu$-bubble prescription function is designed to satisfy $a_0 h^2 - \vert \grad h\vert \ge 0$, the reciprocal of $h$ is $a_0$-Lipschitz on these regions. On each of these two pieces, we thus use Lipschitz extension to extend $1/h$  to a Lipschitz function on $Z$. Extending the partition of unity functions with Lipschitz extension as well, we are then able to patch together these three extensions to get a prescription function $h_k$ on each $M_k$.

In Section \ref{sec: approx}, we use the prescription function $h_k$ to set up a well-posed $\mu$-bubble problem in each $M_k$. We then show that these $\mu$-bubble minimizers converge to the standard minimizer by establishing convergence of the areas and volumes.  Finally, in Section \ref{sec: contra}, we compare the stability inequalities of the $\mu$-bubbles. The primary contribution to the stability inequality on the model comes from the scalar curvature. The corresponding scalar curvature term on the $\mu$-bubbles in $M_k$ differs by a fixed amount and the remaining terms are non-negative and this allows one to obtain a contradiction.\\

\noindent {\bf AI Usage.} We used ChatGPT to explore the literature on intrinsic flat convergence. This is how we learned about the Lipschitz extension idea in the papers \cite{JaureguiLee2021}, \cite{JaureguiPeralesPortegies2025}, \cite{Portegies2015}.\\

\noindent {\bf Acknowledgment.} We would like to thank Christina Sormani for her interst in this work.

\section{Preliminaries} In this section, we discuss some preliminaries on currents and $\mu$-bubbles that we will use throughout the paper. 

\subsection{Currents on Metric Spaces} Intrinsic flat convergence relies on the Ambrosio-Kirchheim \cite{ambrosio2000currents} theory of currents on metric spaces.  Here we mostly summarize notation, along with a few results we will need. We refer the reader to \cite{sormani2011intrinsic} for a very detailed introduction to the Ambrosio-Kirchheim theory.  

Let $Z$ be a complete metric space.  Let $T$ be a current in $Z$.   We will employ the following notation:
\begin{itemize}
\item[(i)] $\bd T$ denotes the boundary of $T$;
\item[(ii)] $\operatorname{spt}(T)$ denotes the support of $T$;
\item[(iii)] $\|T\|$ denotes the mass  measure of $T$;
\item[(iv)] $\M(T)$ denotes the mass of $T$, i.e., $\M(T) = \|T\|(Z)$;
\item[(v)] $\mathbf I_m(Z)$ denotes the set of $m$-dimensional integral currents on $Z$. 
\end{itemize}
\noindent 
Given $T \in \mathbf I_m(Z)$ and a Borel set $A\subset Z$, we write $T \llcorner A$ for the restriction of $T$ to $A$.

\begin{defn}
Assume that $S,T \in \mathbf I_m(Z)$ are integral currents. Then the flat distance between $S$ and $T$ in $Z$ is 
\[
\mathcal F_Z(S,T) = \inf\{\M(U) + \M(V)\},
\]
where the infimum is taken over all $U\in \mathbf I_m(Z)$ and $V\in \mathbf I_{m+1}(Z)$ with $S - T = U + \bd V$. 
\end{defn}

By the work of Wenger \cite{Wenger2007}, if $Z$ is a Banach space and 
\[
\sup_k (\M(T_k) + \M(\bd T_k)) < \infty
\] 
then flat convergence $\mathcal F_Z(T_k,T) \to 0$ is equivalent to weak convergence of currents $T_k \to T$.  We note that, by the Kuratowski embedding, we can always assume that $Z$ is a Banach space in what follows. 

\begin{defn}
Let $(T_k)_{k\in\N}$ and $T$ be elements of $\mathbf I_m(Z)$. We say that $T_k$ converges to $T$ in the $\vf$-sense in $Z$ provided 
$
\mathcal F_Z(T_k,T) \to 0
$
and $\M(T_k) \to \M(T)$. 
\end{defn}

We note that $\vf$-convergence implies convergence of the mass measures. That is, if $T_k \to T$ in the $\vf$-sense in $Z$ then $\|T_k\| \to \|T\|$ as measures.  For a proof, see \cite[Equation (3.7)]{ambrosio2000currents}.

\subsection{Slicing}  Assume that $u\colon Z\to \R$ is a Lipschitz function and let $T\in \mathbf I_m(Z)$ be an integral current.  For $x\in \R$, Ambrosio-Kirchheim define the slices 
\[
\la T,u,x\ra = -\bd \left(T\llcorner u^{-1}(x,\infty)\right) + (\bd T)\llcorner u^{-1}(x,\infty). 
\]
Then one has the following slicing theorem \cite[Theorem 5.6]{ambrosio2000currents}.

\begin{theorem}
    Let $T$ and $u$ be as above. Then the slice $\la T,u,x\ra$ is an integral current in $\mathbf I_{m-1}(Z)$ for almost every $x\in \R$. Moreover, one has the inequality 
    \[
    \int_{-\infty}^\infty \M(\la T,u,x\ra)\, dx \le \lip(u) \M(T). 
    \]
\end{theorem}

In particular, we note that the slicing theorem implies that the restriction $T\llcorner \{u > x\}$ is an integral current for almost every $x\in \R$. 

\subsection{Compactness}

In this subsection, we prove a pair of compactness theorems.  Both follow by combining results of Ambrosio-Kirchheim \cite{ambrosio2000currents} with a simple slicing argument.  We  assume that $(M_k)_{k\in \N}$ and $M$ are smooth, closed, oriented manifolds isometrically embedded in a metric space $Z$ and that $M_k \to M$ in the $\vf$ sense in $Z$. Here we have abused notation and used $M_k$ and $M$ to denote the currents induced by $M_k$ and $M$. 

\begin{prop}
\label{compactness}
Assume that Caccioppoli sets $\Omega_k \subset M_k$ have uniform bounds on the boundary mass $\M(\bd\ll \Omega_k\rr)$. Then, after passing to a subsequence, there is a Caccioppoli set $\Omega\subset M$ such that $(\varphi_k)_\sharp \ll\Omega_k\rr$ flat converges to $\varphi_\sharp \ll \Omega\rr $ in $Z$. Moreover, we also have convergence of the mass measures $\| (\varphi_k)_\sharp \ll\Omega_k\rr\| \to \|\varphi_\sharp \ll \Omega\rr\|$. 
\end{prop}

\begin{proof}
Let $T_k = (\varphi_k)_\sharp \ll\Omega_k\rr$. The function $d_Z(\cdot,M)$ is 1-Lipschitz.  Let $N_\eps(M) = \{d_Z(\cdot, M) \le \eps\}$ denote the closed $\eps$ neighborhood of $M$.  For any fixed $\eps > 0$, we have 
\[
\|T_k\|(Z-N_\eps(M))\to 0
\]
since $M_k$ converges $\vf$ to $M$ in $Z$. Choose a sequence $\eps_\ell \to 0$.  By the above property, we can inductively select $k_\ell > k_{\ell-1}$ so that 
\[
\|T_{k_\ell}\|(Z-N_{\eps_\ell}(M)) < \eps_\ell. 
\]
Then, by slicing theorem, for each $\ell$ we can find some $\eta_\ell \in (\eps_\ell, 2\eps_\ell)$ with the property that $S_\ell = T_{k_\ell} \llcorner N_{\eta_\ell}(M)$ is an integral current such that $\M(\bd S_\ell)$ is uniformly bounded. 

We will abuse notation and write $M_\ell$ for $M_{k_\ell}$ and $T_\ell$ for $T_{k_\ell}$ in the remainder of the proof. 

Next, observe that the currents $S_\ell$ are supported in a common compact set. Indeed, define the set 
\[
K = M \cup \left(\bigcup_{\ell \in \N} M_{\ell} \cap N_{\eta_\ell}(M)\right).
\]
We claim that $K$ is compact.  Clearly, $M$ is compact and each set $M_{\ell} \cap N_{\eta_\ell}(M)$ is compact. It remains to show that any sequence $x_\ell \in M_{\ell} \cap N_{\eta_\ell}(M)$ has a subsequence converging to a point in $M$.  Consider such a sequence. Then by definition there are points $y_\ell \in M$ such that $d_Z(x_\ell,y_\ell) \to 0$.  Since $M$ is compact, the points $y_\ell$ have a subsequence converging to a point $y\in M$ and it is immediate that the corresponding subsequence of $x_\ell$ also converges to $y$. By construction, each current $S_\ell$ is supported in $K$. 

Now by the compactness theorem and closure theorem \cite[Theorem 5.2 and Theorem 8.5]{ambrosio2000currents}, it follows that some subsequence of $S_\ell$ (which we do not relabel) 
converges to a limiting integral current $S$.  Since $\|S_\ell\| \le \|M_\ell\|$ and $\|M_\ell\|\to \|M\|$, it is immediate that $S$ must be supported in $M$. Note also that $M_\ell - S_\ell$ will converge to $M - S$.  We then have 
\begin{align*}
\|M\|(Z) \le \|M-S\|(Z) + \|S\|(Z) &\le \liminf \|M_\ell - S_\ell\|(Z) + \liminf \|S_\ell\|(Z) \\
&\le \liminf (\|M_\ell - S_\ell\|(Z) + \|S_\ell\|(Z))\\
&= \lim \|M_\ell\|(Z) = \|M\|(Z) 
\end{align*}
and therefore equality holds throughout.  
 In particular, we have 
\[
\|S\|(Z) + \|M-S\|(Z) = \|M\|(Z). 
\]
Since $S$ and $M-S$ are supported in $M$, we can identify them with integral currents in $\mathbf I_3(M)$. If we let $\theta$ be the multiplicity function for $S$ then $1-\theta$ is the multiplicity function for $M-S$.  Then we have 
\[
\|S\|(Z) = \int_M \vert \theta\vert \, dv, \quad \|M-S\|(Z) = \int_M \vert 1-\theta\vert\, dv, \quad \|M\|(Z) = \int_M 1\ dv 
\]
and the previous additivity now forces $\theta \in \{0,1\}$ almost-everywhere. Thus $S$ is a Caccioppoli set.  Finally, it is easy to see that $T_\ell$ also converges to $S$ and this completes the proof. 
\end{proof}

We now record a specialized compactness result that will be needed later to ensure we can construct {\it connected} $\mu$-bubbles.

\begin{prop}
\label{compactnessII}
Assume that $\Sigma_k$ are smooth, closed, 2-sided surfaces in $M_k$ and that $\Sigma$ is a smooth, closed, 2-sided surface in $M$.  Assume that $(\varphi_k)_\sharp \ll \Sigma_k\rr$ flat converges to $\varphi_\sharp \ll \Sigma\rr$ in $Z$ and that the mass measures also converge. For each $k$, let $\Lambda_k$ be a connected component of $\Sigma_k$.  Then, after passing to a subsequence, either $(\varphi_k)_\sharp \ll \Lambda_k\rr \to \varphi_\sharp \ll \Sigma\rr$ or $(\varphi_k)_\sharp \ll \Lambda_k\rr \to 0$. 
\end{prop}

\begin{proof}
By the same slicing argument as above, after passing to a subsequence, we can get convergence $(\varphi_k)_\sharp\ll\Lambda_k\rr \to S$ for an integral current $S$ on $Z$.  Since $\bd \Lambda_k = 0$ for each $k$, we have $\bd S = 0$.  Also, since 
\[
\|(\varphi_k)_\sharp\ll\Lambda_k\rr \| \le \|(\varphi_k)_\sharp\ll\Sigma_k\rr\|,
\]
it follows that $S$ is supported in $\varphi(\Sigma)$.  Thus we can identify $S$ with a closed, 2-dimensional integral current $\Lambda$ on $\Sigma$. Then by the constancy theorem, we have $\Lambda = m \Sigma$ for some integer $k$.  Since $\|(\varphi_k)_\sharp \ll \Sigma_k\rr \| \to \|\varphi_\sharp \ll \Sigma \rr \|$, it must be that $m = 0$ or $m=1$ and the result follows. 
\end{proof} 

\subsection{Lipschitz Extensions and Smoothing}
We start by recalling the following basic fact about the existence of Lipschitz extensions due to McShane \cite{McShane1934}. 

\begin{prop}
\label{extension}
    Assume that $Z$ is a metric space and $f$ is an $L$-Lipschitz function on $A \subset Z$. Then the function 
    \[
    F(z) = \inf_{a\in A} \left(f(a) + Ld_Z(z,a)\right)
    \]
    is an $L$-Lipschitz function on $Z$ which agrees with $f$ on $A$.  
\end{prop}

Note that if $\pi \colon N\to M$ is $1$-Lipschitz and $h$ is a smooth function on $M$ then one has 
\[
\vert \grad^N(h\circ \pi)(x)\vert \le \vert \grad^M h (\pi(x))\vert.
\]
This property played an important role in our previous argument about VADB convergence.  It is used to facilitate the comparison of stability inequalities, which contain a term related to the gradient of the prescription function. We need to get a comparable property in the intrinsic flat setting.  We note that Portegies \cite{Portegies2015} demonstrated a result of this exactly this type to prove the lower semi-continuity of Laplace eigenvalues under intrinsic flat convergence.  For our purposes, it is simpler to use the following more sophisticated extension theorem \cite{DiMarinoGigliPratelli2020} that appeared after the work of Portegies.

Let $X$ be a metric space and let $Y \subset X$. Let $f$ be a Lipschitz function on $Y$. For each $y\in Y$ define the asymptotic Lipschitz constant 
\[
\operatorname{Lip}(f,y,Y) = \lim_{r\to 0} \sup \left\{ \frac{\vert f(y_1) - f(y_2)\vert}{d(y_1,y_2)}: y_1,y_2 \in Y \cap B_r(y),\ y_1\neq y_2\right\}. 
\]
Then one has the following extension result \cite{DiMarinoGigliPratelli2020}. 

\begin{prop}
\label{improved-extension} 
Let $X$ be a metric space and let $A \subset X$. Let $f$ be an $L$-Lipschitz function on $A$.  Then for every $\eps > 0$ there is an $(L+\eps)$-Lipschitz function $F$ extending $f$ to all of $X$ which satisfies $\operatorname{Lip}(f,a,A) = \operatorname{Lip}(F,a,X)$ for all $a\in A$. 
\end{prop}

\begin{rem}
The extension $F$ constructed in this theorem has the form 
\[
F(z) = \inf_{a\in A} \left(f(a) + \text{pen}_a(d_Z(z,a))\right) 
\]
for a family of non-negative functions $\text{pen}_a$ indexed by $a\in A$. This family $\text{pen}_a$ has the property that there is a continuous, increasing function $\omega\colon (0,\infty) \to (0,\infty)$ with $\omega(t) \to 0$ as $t\to 0$ such that 
\[
\text{pen}_a(t) \ge \omega(t)
\]
for all $a\in A$ and $t > 0$. Moreover, this $\omega$ depends only on $L$ and $\eps$ and not $f$. It is clear from the formula that $F$ will be non-negative if $f$ is non-negative. 
\end{rem}

Finally, we recall a well-known approximation theorem for Lipschitz functions on a Riemannian manifold. 

\begin{prop}
Let $f$ be a Lipschitz function on a smooth, closed manifold $N$. Then for any $\eps > 0$ there is a smooth function $\tilde f$ on $N$ such that 
\[
\sup_N \vert \tilde f - f \vert < \eps 
\]
and moreover 
\[
\vert \grad \tilde f(p)\vert \le \eps + \operatorname*{ess\, sup}_{q\in B_N(p,\eps)} \vert \grad f(q)\vert
\]
for all $p\in N$. 
\end{prop}

\subsection{Review of \texorpdfstring{$\mu$}{mu}-bubbles} 

Suppose $(X^3,g)$ is a compact Riemannian manifold with boundary $\partial X=\partial_+X\sqcup \partial_-X$, where neither of $\partial_{\pm}X$ is empty. Suppose $h$ is a smooth function defined on $\text{Int}(X)$ such that $h\to\pm \infty$ as $x\to \partial_{\pm}X$. Fix a Caccioppoli set $\Omega_0\subset X$ with smooth boundary containing $\partial_+X$, consider the $\mu$-bubble functional associated with the prescribed  function $h$:
\[
\mathcal A^h(\Omega):=\mathcal H^2(\partial^*\Omega)-\int_X(\chi_{\Omega}-\chi_{\Omega_0})h\,dv_g,
\]
where $\Omega\subset X$ is a Caccioppili set which satisfies $\Omega\Delta \Omega_0\subset \text{Int}(X)$, and $\partial^*\Omega$ is the reduced boundary of $\Omega$ in $\text{Int}(X)$.

\begin{prop}[Gromov\cite{gromov2019four}, Zhu\cite{zhu2021width}]
    There exists a smooth minimizer $\Omega$ for $\mathcal A^h$ with $\Omega\Delta \Omega_0\subset\subset \text{Int}(X)$.
\end{prop}

The smooth minimizer of $\mathcal A^h$ is called a \textit{$\mu$-bubble}.

\begin{prop}[Variation formulas]
    Suppose $\Omega\in\mathcal C(X)$ is a smooth minimizer of $\mathcal A^h$, then $\Sigma=\partial\Omega$ is a smooth hypersurface separating $\partial_-X$ and $\partial_+X$, with 
    \[
    H_{\Sigma}=h.
    \]
    For any smooth function $\psi$ on $\Sigma$, the second variation of the $\mu$-bubble functional gives
    \[
    \int_{\Sigma}-\psi\Delta_{\Sigma}\psi-\left(\ric(\nu,\nu)+\|A_{\Sigma}\|^2\right)\psi^2-\langle \nabla h,\nu\rangle \psi^2\, da_g\geq 0,
    \]
    where $\nu$ is the unit normal vector of $\Sigma$ pointing out of $\Omega$.
\end{prop}

Taking $\psi=1$, the Schoen-Yau rearrangement gives 
\[
\int_{\Sigma}\frac{R_g}{2}+\frac{\|\mathring{A_{\Sigma}}\|^2}{2}+\frac{3}{4}h^2+\nu(h)\leq 2\pi\chi(\Sigma).
\]

\section{Constructions on \texorpdfstring{$M$}{M}}
\label{sec: mu-bubble}

In this section, we begin the proof of Theorem \ref{theorem-main}. Assume that $M_k$ and $M$ are smooth, closed, oriented 3-manifolds and that $M_k\to M$ in the volume preserving intrinsic flat sense. 
Then by \cite[Theorem 4.2]{sormani2011intrinsic}, one can find a complete, separable metric space $Z$ and isometric embeddings $\varphi_k\colon M_k \to Z$ and $\varphi\colon M\to Z$ such that $(\varphi_k)_\sharp \llbracket M_k\rrbracket$ flat converges to $\varphi_\sharp \llbracket M\rrbracket$ in $Z$.   By the Kuratowski embedding, we can assume that $Z$ is in fact a separable Banach space. This ensures that flat convergence and weak convergence of currents agree \cite{Wenger2007}. 

\subsection{Zooming In} 
Assume for contradiction that each $M_k$ has non-negative scalar curvature, but $M$ has a point $p$ with negative scalar curvature. We begin in the same manner as \cite{mazurowski2026scalar}.  Namely, we rescale $M$ by a large factor to zoom in near $p$.  In doing so, we can ensure that the rescaled manifold (still denoted by $M$) satisfies  
\begin{equation}
\label{zoom-in}
\frac{R}{2} + \frac{\|\mathring A\|^2}{2} + \vert \grad^M H\vert + \nu(H) < 0
\end{equation}
on every distance sphere centered at $p$ with radius at most 10.  Here $H$ denotes the function on $B_M(p,10) - \{p\}$ whose value at $x$ is the mean curvature of the  sphere $\{d_M(\cdot,p) = d_M(x,p)\}$ at the point $x$, and $\nu$ is the unit normal vector field to the foliation by distance spheres.  See \cite[Section 3.1]{mazurowski2026scalar} for further details. We rescale each $M_k$ and $Z$ by the same factor, and continue to denote the rescaled objects by $M$, $M_k$, and $Z$.

\subsection{Defining a Prescription Function} 
Choose a sequence of points $p_k \in M_k$ with $\varphi_k(p_k)\to \varphi(p)$ in $Z$. In what follows, we will sometimes implicitly drop the $\varphi_k$ and $\varphi$ and identify $M_k$ and $M$ with subsets of $Z$.   
By \cite[Lemma 31(b)]{jauregui2021lower}, we can choose $0 < r_1 < r_2 < r_3 < r_4 < r_5 < r_6 < r_7< 5$  so that the annular type regions 
\[
A_{k,i,j} = \cl B_{M_k}(p_k,r_j) - B_{M_k}(p_k,r_i)
\]
are Caccioppoli sets in $M_k$ which converge in the $\mathcal V\mathcal F$ sense in $Z$ to 
\[
A_{i,j} = \cl B_M(p,r_j) - B_M(p,r_i)
\]
as $k\to \infty$ for all $i<j$.  Moreover, after passing to a subsequence, we can ensure that $\area_{g_k}(\bd B_{M_k}(p_k,r_i)) \to \area_g(\bd B_M(p,r_i))$ for all $i$. 

To see that this last property is possible, note that the co-area formula implies that 
\begin{gather*} 
\vol_{g_k}(A_{k,1,7}) = \int_{r_1}^{r_7} \area_{g_k}(\bd B_{M_k}(p_k,r))\, dr,\\
\vol_{g}(A_{1,7}) = \int_{r_1}^{r_7} \area_{g}(\bd B_{M}(p,r))\, dr.
\end{gather*} 
By \cite[Lemma 31(a)]{jauregui2021lower}, the balls $B_{M_k}(p_k,r)$ converge $\vf$ in $Z$ to $B_M(p,r)$ for almost every $r$.  This implies that 
\[
\area_g(\bd B_M(p,r))\le \liminf \area_{g_k}(\bd B_{M_k}(p_k,r))
\]
for almost every $r$. Hence Fatou's lemma implies that 
\begin{align*}
    \vol_g(A_{1,7}) &= \int_{r_1}^{r_7} \area_{g}(\bd B_{M}(p,r))\, dr\\
    &\le \int_{r_1}^{r_7} \liminf \area_{g_k}(\bd B_{M_k}(p_k,r))\, dr \\
    &\le \liminf \int_{r_1}^{r_7}\area_{g_k}(\bd B_{M_k}(p_k,r))\, dr\\
    &= \liminf \vol_{g_k}(A_{k,1,7}) = \vol_g(A_{1,7}), \phantom{\int} 
\end{align*}
where we used the $\vf$ convergence of the annuli in the last line. Therefore, equality holds throughout and so (after passing to a subsequence) we must have 
\[
\area_{g_k}(\bd B_{M_k}(p_k,r)) \to \area_g(\bd B_M(p,r))
\]
for almost-every $r$, as needed. 

For simplicity, let us suppose that $r_1 = 1$ and $r_7 = 3$ and that $r_4$ is very close to $2$. As above, let $H$ be the function on $B_M(p,5) - \{p\}$ whose value is the mean curvature of the foliation by distance spheres.  We let $f$ be the function from \cite[Lemma 34]{mazurowski2026scalar}, and then we define a function $h$ on 
\[
A := B_M(p,r_7) - \cl B_M(p,r_1)
\]
by setting $h(t) = H + f(t)$ on $\{d_M(\cdot,p)=t\}$. This function $h$ has the following properties:
\begin{itemize}
\item[(i)] $h\to \infty$ as $d_M(\cdot,p)\to r_1$,
\item[(ii)] $h\to-\infty$ as $d_M(\cdot,p)\to r_7$,
\item[(iii)] $h > H$ inside $\bd B_M(p,r_4)$,
\item[(iv)] $h < H$ outside $\bd B_M(p,r_4)$, 
\item[(v)] $h=H$ and $\nu(h) = \nu(H)$ on $\bd B_M(p,r_4)$. 
\end{itemize}
Moreover, for any $a_0 > 0$, the function $h$ satisfies 
\begin{equation}
\label{eq10} 
a_0 h^2 - \vert \grad h\vert \ge 0
\end{equation} 
when $d_M(\cdot,p)$ is sufficiently close to $r_1$ or $r_7$. Although this property is stated in \cite{mazurowski2026scalar} with the constant $3/4$, the proof shows that this will in fact hold for any positive constant $a_0$. We will specify the precise value of $a_0$ later.  We can suppose that $r_3$ and $r_5$ are chosen so that \eqref{eq10} holds on $A_{1,3}$ and on $A_{5,7}$ and so that $h > 0$ on $A_{1,3}$ and $h<0$ on $A_{5,7}$. 

\begin{figure}[H]
\includegraphics[width=4in]{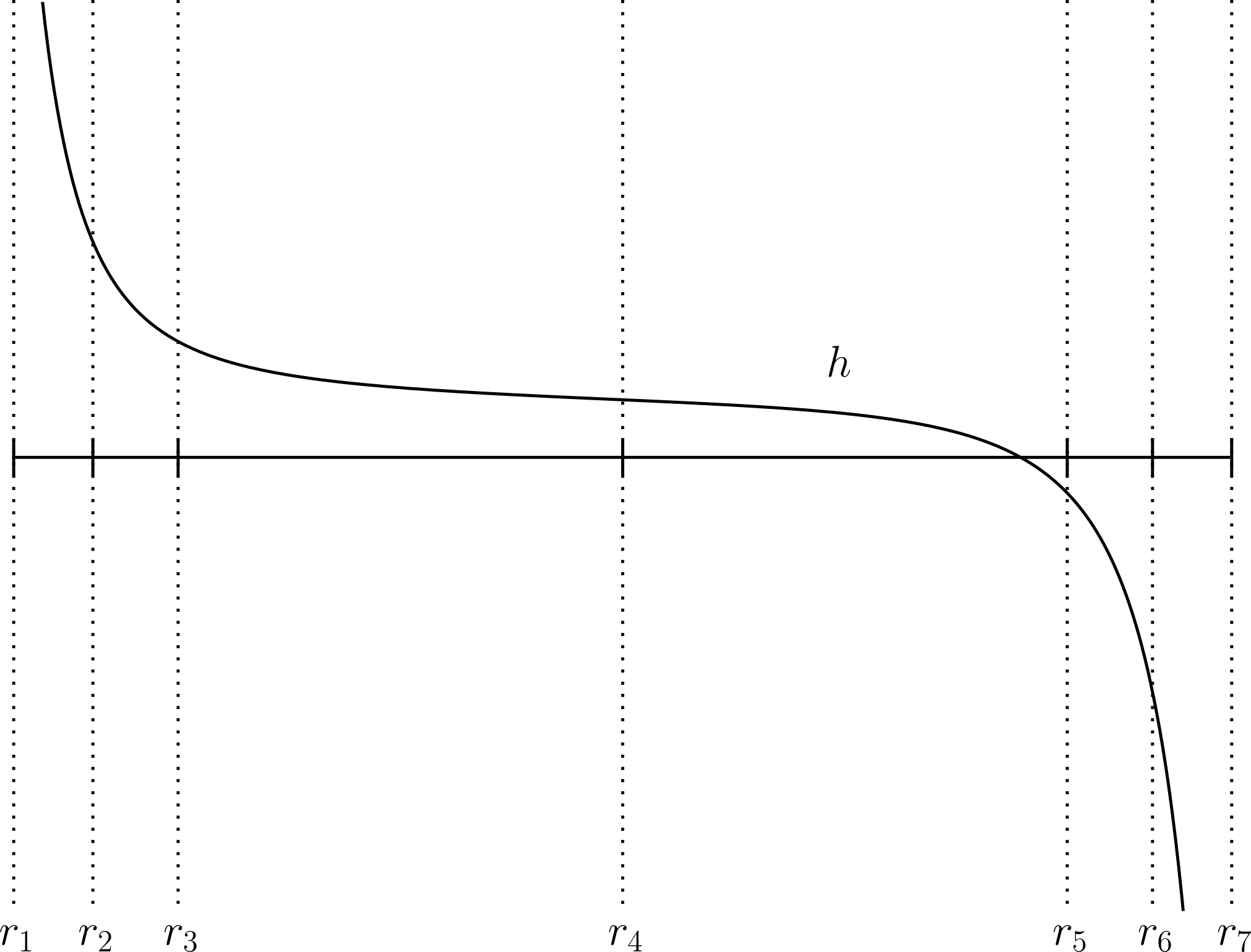}
\caption{The prescription function \texorpdfstring{$h$}{h}}
\end{figure}

\subsection{The Model Problem}

 Define $A = A_{1,7} = \{r_1 \le d_M(\cdot, p) \le  r_7\}$.  Let $\bd_+ A = \{d_M(\cdot, p) = r_1\}$ denote the inner boundary component and let $\bd_- A = \{d_M(\cdot, p) = r_7\}$ denote the outer boundary component.  Define the reference region $\Omega_0 = B_M(p,r_4)$.  For any Caccioppoli set $\Omega\subset M$ with $\Omega\operatorname{\Delta} \Omega_0$ compactly contained in the interior of $A$, we define 
 \[
 \mathcal A^h(\Omega) = \M_g(\ll \bd \Omega\rr) - \int (\chi_\Omega - \chi_{\Omega_0}) h\, dv. 
 \]
As in \cite[Propositions 36-37]{mazurowski2026scalar}, the set $\Omega_0$ is the unique minimizer of $\mathcal A^h$ in the above class of Caccioppoli sets and $\bd \Omega_0$ satisfies 
\begin{equation}
\int_{\bd \Omega_0} \frac{R_g}{2} + \frac{\|\mathring A\|^2}{2} + \frac{3}{4}h^2 + \nu(h)\, da = 4\pi,
\end{equation} 
as a degenerate stable critical point of $\mathcal A^h$ with first eigenfunction equal to $1$. Combined with \eqref{zoom-in}, it follows that 
\begin{equation} 
\label{key-inequality} 
\int_{\bd \Omega_0} \frac 3 4 h^2 - \vert \grad^M h\vert\, da > 4\pi. 
\end{equation} 
This is the key inequality that captures the negative scalar curvature of $M$ at $p$. 

To conclude this section, we note that the class of competitors in the $\mu$-bubble problem can actually be enlarged to include all Caccioppoli sets $\Omega\subset M$ such that $\Omega\operatorname{\Delta}\Omega_0$ is supported in the {\it closed} set $A$.  Indeed, by construction of $h$, the function $(\chi_\Omega - \chi_{\Omega_0}) h$ is non-positive on a fixed neighborhood of $\bd A$ that does not depend on $\Omega$.  This implies that 
\[
\int (\chi_\Omega - \chi_{\Omega_0})h\, dv \in [-\infty,\infty)
\]
is a well-defined extended real number, and therefore that $\mathcal A^h(\Omega)$ is well-defined (possibly equal to $\infty$) for any such competitor.  The set $\Omega_0$ still minimizes within this larger class.  Indeed, fix a very large number $B_1 > 0$ so that 
\[
B_1 > \vert H\vert 
\]
on $A$.  Let $U_+$ be a neighborhood of $\bd_+ A$ where $h > B_1$ and let $U_-$ be a neighborhood of $\bd_- A$ where $h<-B_1$.  Let
\[
B_2 = \sup_{A - (U_+ \cup U_-)} \vert h\vert < \infty
\]
and then define the truncated function $h_B = \min\{B, \max\{-B,h\}\}$ where $B = \max\{B_1,B_2\}$.  Then $h_B$ is a bounded Lipschitz function defined on all of $A$ which agrees with $h$ on $A - (U_+ \cup U_-)$ and which satisfies $h_B > B_1$ on $U_+$ and $h_B < -B_1$ on $U_-$. For any $\Omega$ in the enlarged class, we have 
\[
(\chi_\Omega - \chi_{\Omega_0})h \le (\chi_\Omega - \chi_{\Omega_0})h_B
\]
and therefore $\mathcal A^{h_B}(\Omega) \le \mathcal A^h(\Omega)$.  Finally, the same divergence theorem argument \cite[Proposition 36]{mazurowski2026scalar} then shows that 
\[
\mathcal A^{h_B}(\Omega) \ge \mathcal A^{h_B}(\Omega_0) = \area_g(\bd \Omega_0) =  \mathcal A^h(\Omega_0), 
\]
with equality if and only if $\Omega = \Omega_0$.

\section{Transferring The Prescription Function}
\label{sec: Lip}

The next step in the argument is to transfer the prescription function $h$ from $M$ to a prescription function $h_k$ on $M_k$.  In the VADB case \cite{mazurowski2026scalar}, given a 1-Lipschitz projection $\pi_k\colon M_k\to M$ we could simply set $h_k = h\circ \pi_k$.  Such Lipschitz projection is not available in the intrinsic flat setting, so we will instead make use of Lipschitz extension followed by restriction as in \cite{JaureguiLee2021,JaureguiPeralesPortegies2025,Portegies2015}.  The construction is somewhat technical, so we first give an overview of the strategy.  

\subsection{Overview} We would like to extend $h$ to a function on all of $Z$ and then restrict to $M_k$ to get functions $h_k$. However, we cannot directly apply Lipschitz extension because $h$ is not Lipschitz and blows up to $\pm \infty$ along $\bd A$.  Moreover, the function $h$ satisfies 
\begin{equation}
\label{eq90}
a_0 h^2 - \vert \grad h\vert \ge 0
\end{equation} 
near $\bd A$ and we need to make sure an analogous property continues to hold for $h_k$. 

Because of this, we break $h$ into three pieces $f_1,f_2,f_3$ that reflect the behavior of $h$ near $\bd_+ A$, the middle region of $A$, and $\bd_- A$ respectively.  We then define a partition of unity $\theta_1,\theta_2,\theta_3$ so that $h = \theta_1 f_1 + \theta_2 f_2 + \theta_3 f_3$.  Lipschitz extension with control over the asymptotic Lipschitz constants can then be used to transfer each $\theta_i$ to a function $\theta_{i,k}$ on $M_k$, and to transfer  $f_2$ to a function $f_{2,k}$ on $M_k$.  

It  remains to transfer the functions $f_1$ and $f_3$.  We cannot immediately transfer these using Lipschitz extension because they blow up to $\pm \infty$ and are not Lipschitz functions.  Nevertheless, equation \eqref{eq90} suggests a remedy.  Indeed, \eqref{eq90} is equivalent to a Lipschitz bound on the functions $u_1 = 1/f_1$ and $u_3 = -1/f_3$.  We thus transfer $u_1$ and $u_3$ to functions $u_{1,k}$ and $u_{3,k}$ on $M_k$ using Lipschitz extension. This has the pleasant side effect that $f_{1,k} = 1/u_{1,k}$ and $f_{3,k} = -1/u_{3,k}$ will automatically satisfy \eqref{eq90}, as desired. We reassemble these functions to define $h_k$ on $M_k$. Finally, we take smooth approximations $\tilde h_k$ to $M_k$ as our $\mu$-bubble prescription functions.  

\subsection{Technical Details} 
We now give the precise details.  Recall that 
\[
A_{i,j} = \cl B_M(p,r_j) - B_M(p,r_i). 
\]
Choose a smooth partition of unity $\theta_1 + \theta_2 + \theta_3 = 1$ on $A$ with the following properties: 
\begin{itemize}
\item[(i)] $\theta_1 \equiv 1$ on $A_{1,2}$ and $\theta_2 \equiv 1$ on $A_{3,5}$ and $\theta_3 \equiv 1$ on $A_{6,7}$. 
\item[(ii)] $\theta_1 \equiv 0$ outside $A_{1,3}$ and $\theta_2 \equiv 0$ outside $A_{2,6}$ and $\theta_3 \equiv 0$ outside $A_{5,7}$. 
\end{itemize}
It is easy to construct such functions. 

\begin{figure}[H]
    \includegraphics[width=4in]{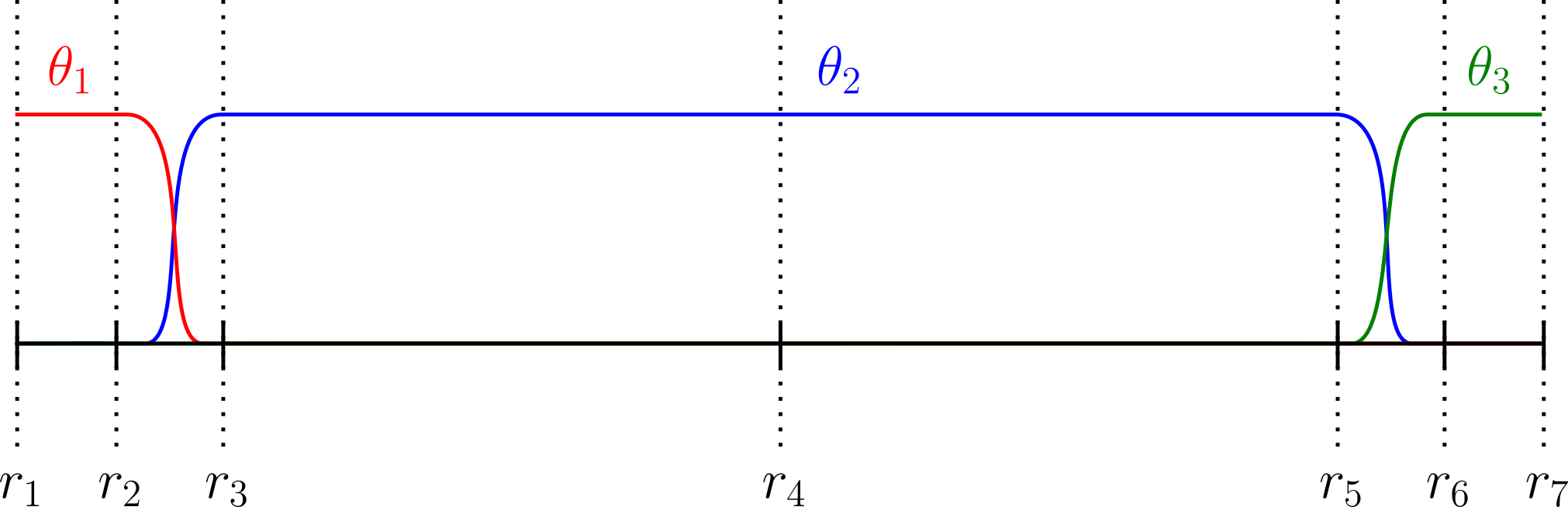}
    \caption{The partition of unity}
\end{figure}

Next, we obtain a suitable decomposition of $h$. 

\begin{prop} 
Assume that $r_3$ and $r_5$ are chosen suitably so that $h > 0$ on $A_{1,3}$ and $h<0$ on $A_{5,7}$. Then there exist Lipschitz functions $f_1$, $f_2$, and $f_3$ on $A$ with the following properties. 
\begin{itemize}
\item[(i)] The function $f_1$ is positive, and $f_1 \equiv h$ on $\supp(\theta_1)$, and $f_1\equiv c_1 > 0$ is constant outside $A_{1,3}$, and $f_1$ satisfies 
\[
a_0 f_1^2 - \vert \grad f_1\vert \ge 0
\]
everywhere on the interior of $A$. 
\item[(ii)] The function $f_2$ satisfies $f_2 \equiv h$ on $\supp(\theta_2)$, and there is a large positive constant $B$ such that $f_2\equiv B$ on $A_{1,2}$ and $f_2\equiv -B$ on $A_{6,7}$. 
\item[(iii)] The function $f_3$ is negative, and $f_3\equiv h$ on $\supp(\theta_3)$, and $f_3\equiv c_3 < 0$ is constant outside $A_{5,7}$, and $f_3$ satisfies 
\[
a_0 f_3^2 - \vert \grad f_3\vert \ge 0
\]
everywhere on the interior of $A$.
\end{itemize} 
\end{prop} 

\begin{proof}
This is straightforward. 
\end{proof}

By construction, we have $h = f_1\theta_1 + f_2\theta_2 + f_3\theta_3$ on $A_{1,7}$.  The next step is to extend the functions $f_i$ and $\theta_i$ to all of $Z$.  We first extend $\theta_i$ to $M$ by 1 and 0 appropriately and then use the construction of Proposition \ref{improved-extension} to get non-negative Lipschitz extensions $\Theta_i$ of these non-negative functions to all of $Z$.  Replacing $\Theta_i$ with $\min\{\Theta_i,1\}$ we can assume $0\le \Theta_i \le 1$. Then we restrict $\Theta_i$ to $M_k$ to get $\theta_{i,k}$.

 The function $f_2$ is extended similarly. We first extend $f_2$ to all of $M$ via $B$ and $-B$. Then we find a Lipschitz extension $F_2$ to all of $Z$ using Proposition \ref{improved-extension}. Replacing $F_2$ by $\min\{B,\max\{-B,F_2\}\}$ 
 if necessary, we can assume that $F_2$ takes values in $[-B,B]$. Then we restrict $F_2$ to $M_k$ to obtain $f_{2,k}$. 

 \begin{figure}[H]
    \includegraphics[width=4in]{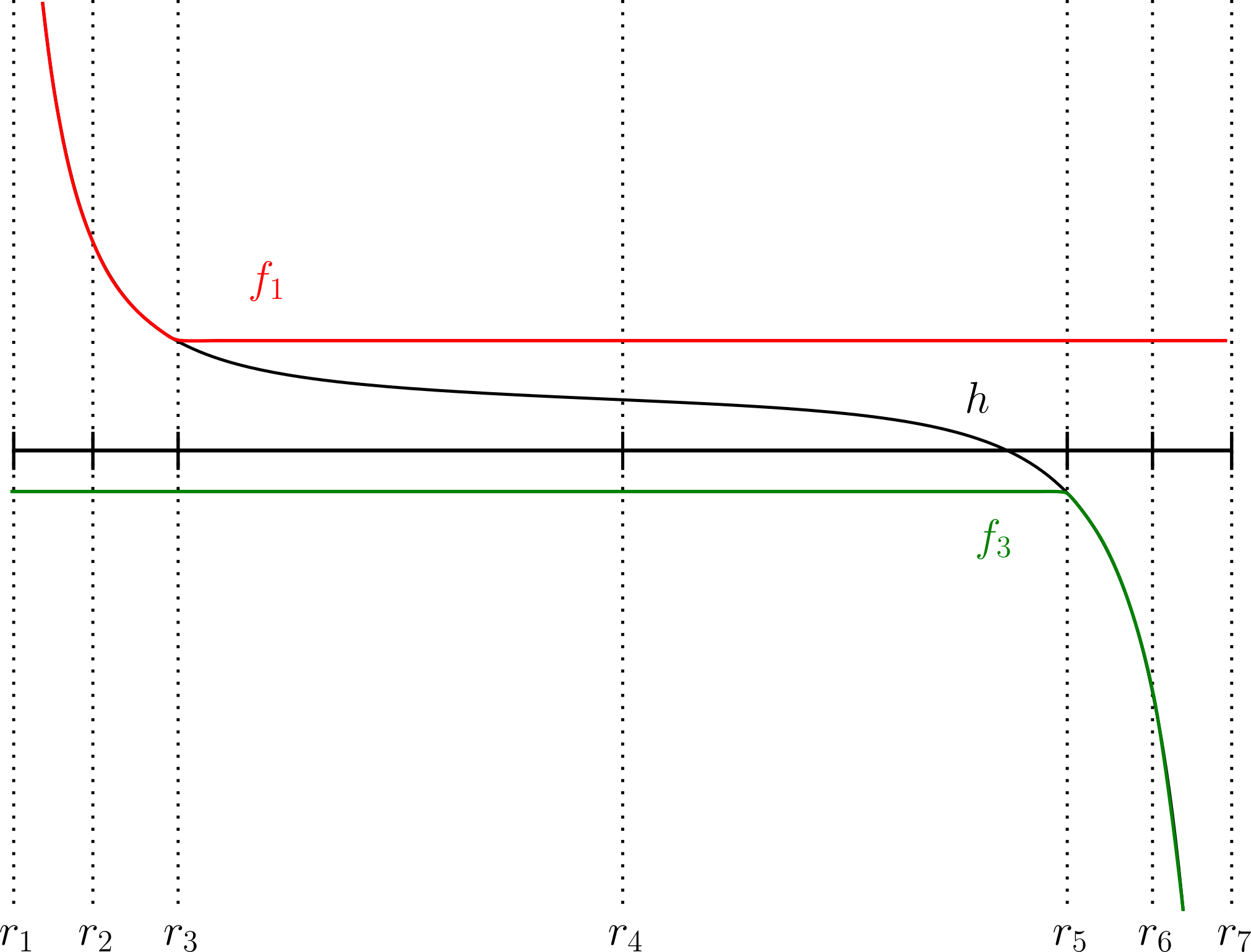}
    \caption{The functions $f_1$ and $f_3$}
\end{figure}

The extension of $f_1$ and $f_3$ is more complicated since these functions are not globally Lipschitz. Instead, consider 
\[
u_1 = \frac 1 {f_1}. 
\]
Then $u_1$ is $a_0$-Lipschitz since 
\[
\vert \grad u_1\vert = \frac{\vert \grad f_1\vert}{f_1^2} \le a_0.
\]
We extend $u_1$ to all of $M$ by $0$ and $1/c_1$ as appropriate. Then we extend to a $2a_0$-Lipschitz function $U_1$ on all of $Z$, and we restrict to get non-negative functions $u_{1,k}$ on $M_k$.

We follow a similar process for $f_3$.   Define 
\[
u_3 = -\frac{1}{f_3},
\]
and note that this is a non-negative $2a$-Lipschitz function. We extend $u_3$ to all of $M$ by 0 and $-1/c_3$ as appropriate. Then we obtain a Lipschitz extension $U_3$ on all of $Z$, and we restrict to get non-negative functions $u_{3,k}$ on $M_k$.  

\begin{figure}[H]
\includegraphics[width=4in]{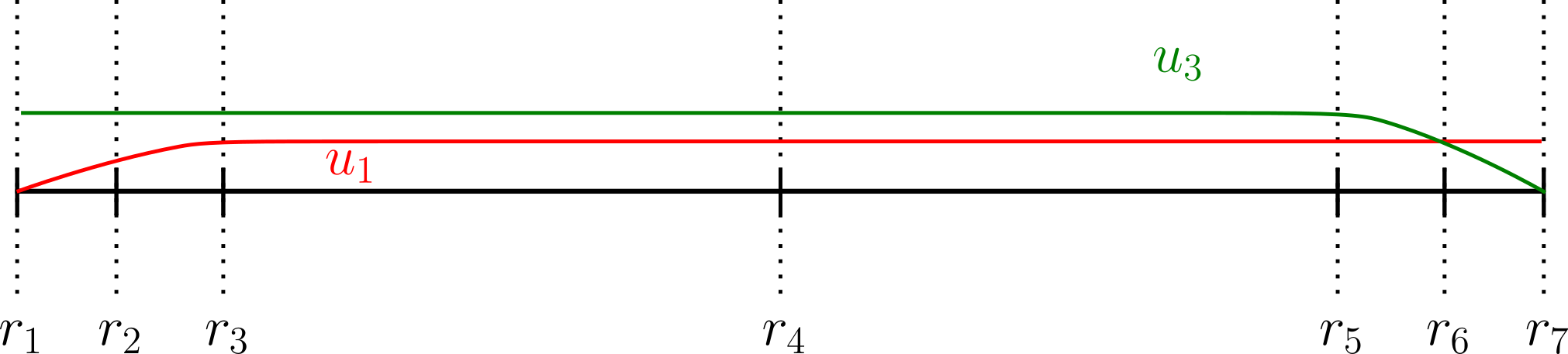}
\caption{The functions $u_1$ and $u_3$}
\end{figure}

Next, we reassemble these functions to define $h_k$.   

\begin{prop}
\label{delta-choice}
There is a sequence $\delta_k\to 0$ so that 
\[
M_k \llcorner (\{U_1\ge \delta_k\} \cap \{U_3\ge \delta_k\}) \to M\llcorner (\{U_1 > 0\}\cap \{U_3 > 0\})
\]
in the $\vf$ sense in $Z$ as $k\to \infty$.  \end{prop}

\begin{proof} Consider the Lipschitz function $U = \min\{U_1,U_3\}$. Then for any $\eta > 0$, we have 
\[
\{U_1\ge \eta\} \cap \{U_3\ge \eta\} = \{U\ge \eta\}. 
\]
It now follows from \cite[Lemma 27, Lemma 28]{jauregui2021lower} that 
\[
M_k \llcorner \{U\ge \eta\} \to M\llcorner \{U\ge \eta\}, \quad \vf \text{ in } Z
\]
for almost every $\eta > 0$.  Choose a sequence $\eta_\ell \to 0$ so that 
\[
T_{k,\ell} := M_k \llcorner \{U\ge \eta_\ell\} \to M\llcorner \{U\ge \eta_\ell\}, \quad \vf \text{ in } Z
\]
for all $\ell$ and so that $M\cap \{U\ge \eta_\ell\}$ is an integral current for all $\ell$. Then it is clear from the construction that $M\cap \{U\ge \eta_\ell\}$ converges $\vf$ to $M\cap \{U > 0 \} = A$ as $\ell \to \infty$. The result now follows by choosing a suitable diagonal sequence. 
\end{proof} 

Define the regions 
\[
D_k = M_k \cap (\{U_1 \ge \delta_k\} \cap \{U_3\ge \delta_k\}).  
\]
Then define functions $h_k$ on $D_k$  by 
\begin{gather*}
h_k = \frac{\theta_{1,k}}{u_{1,k}-\delta_k} + f_{2,k}\theta_{2,k} - \frac{\theta_{3,k}}{u_{3,k}-\delta_k}.
\end{gather*} 
We now need to verify a long list of properties that follow from the explicit Lipschitz extension formula.  We first prove a lemma. 

\begin{lem}\label{lem: triangle}
Assume that $q \in M_k$ and $a \le d_Z(q,p_k) \le b$ and that $z\in M$ satisfies  $d_Z(q,z) \le \delta$.  Then  
\[
a - 2\delta \le d_Z(z,p) \le b + 2\delta,
\]
for $k$ sufficiently large.
\end{lem}

\begin{proof}
First, note that 
\[
d_Z(z,p) \le d_Z(z,q) + d_Z(q,p_k) + d_Z(p_k,p) \le b + 2\delta
\]
for large $k$ since $d_Z(p_k,p) \to 0$. Second, note that 
\[
d_Z(q,p_k) \le d_Z(q,z) + d_Z(z,p) + d_Z(p,p_k)
\]
which implies that 
\[
d_Z(z,p) \ge d_Z(q,p_k) - d_Z(q,z) - d_Z(p,p_k) \ge a - 2\delta
\]
for large $k$ since $d_Z(p_k,p) \to 0$. The lemma now follows. 
\end{proof} 

Now we prove the all of the needed  properties. First, we prove properties that do not involve the gradient. Let $N_\eps(M)$ denote the  $\eps$-neighborhood of $M$ in $Z$. 

\begin{prop}
\label{listofproperties}
The following properties hold: 
\begin{itemize}
\item[(i)] We have $\theta_{1,k} \ge c > 0$ on $B_{M_k}(p_k,r_2)$ for large $k$. 
\item[(ii)] We have $\theta_{3,k} \ge c > 0$ on $M_k - B_{M_k}(p_k,r_6)$ for large $k$. 
\item[(iii)] We have $u_{1,k} \ge c > 0$ on $M_k - B_{M_k}(p_k,r_2)$ for large $k$.  
\item[(iv)] We have $u_{3,k} \ge c > 0$ on $B_{M_k}(p_k,r_6)$ for large $k$. 
\item[(v)] For every $\eps >0$ there is a $\delta > 0$ so that 
\[
\sup_{A_{k,3,5}\cap N_\delta(M)} \vert \theta_{2,k}-1\vert < \eps
\]
 for large $k$. 
\item[(vi)] For every $\eps > 0$ there is a $\delta > 0$ so that  
\[
\sup_{(M_k - B_{M_k}(p_k,r_3)) \cap N_{\delta}(M)} \theta_{1,k} \le \eps
\]
 for large $k$. 
\item[(vii)] For every $\eps > 0$ there is a $\delta > 0$ so that 
\[
\sup_{B_{M_k}(p_k,r_5)\cap N_\delta(M)} \theta_{3,k} \le \eps
\]
 for large $k$.
\item[(viii)] For every $\eps > 0$ there is a $\delta > 0$ so that 
\[
\sup_{(M_k-A_{k,2,6}) \cap N_{\delta}(M)} \theta_{2,k} \le \eps
\]
for large $k$.
\end{itemize}
\end{prop}

\begin{proof}
We start by checking (i).  Note that by construction the function $\Theta_1$ is $2L$-Lipschitz for a universal constant $L$.  We can suppose without loss of generality that $L$ is large, as specified later.  Note that the family of penalty functions used in the definition of $\Theta_1$ satisfies $\text{pen}_x(t) \ge \omega(t)$ for some modulus $\omega$ that depends only on $L$.   Consider a point $q\in B_{M_k}(p_k,r_2)$.  There are two possibilities.  First, suppose that 
\[
d_Z(q,M) \ge \frac{1}{10L}.
\]
Then by construction, we have 
\[
\theta_{1,k}(q) = \Theta_1(q) \ge \min_{M} \theta_1 + \omega(d_Z(q,M)) \ge c > 0
\]
for the universal constant 
\[
c = \omega\left(\frac{1}{10L}\right). 
\]
On the other hand, suppose that 
\[
d_Z(q,M) \le \frac{1}{10L}. 
\]
Then by Lemma \ref{lem: triangle}, there is a point $z$ which belongs to a $\frac{1}{5L}$ neighborhood of $B_M(p,r_2)$ in $M$ and which satisfies $d_Z(q,z) \le \frac{1}{10L}$. 
By choosing $L$ large, we can suppose $\theta_1$ is at least $\frac{9}{10}$ on the $\frac{1}{5L}$-neighborhood of $B_{M}(p,r_2)$ in $M$.  Then since $\Theta_1$ is $2L$-Lipschitz, it follows that 
\[
\Theta_1(q) \ge \frac{9}{10} - 2L \left(\frac{1}{10L}\right) \ge c > 0.
\]
Hence in both cases we have $\theta_{1,k}(q) \ge c > 0$ and (i) is proven.  Properties (ii), (iii), and (iv) follow similarly. 

Next, we prove property (v). This follows easily from the Lipschitz extension property and Lemma \ref{lem: triangle}. Indeed, there is a universal constant $L$ such that the extension $\Theta_2$ is $2L$-Lipschitz.  Given $\eps > 0$, we choose $\delta = \frac{\eps}{4L}$. Consider a point $q\in A_{k,3,5}\cap N_\delta(M)$. By the lemma, there is a point $z$ in the $2\delta$-neighborhood of $A_{3,5}$ in $M$ which satisfies $d_Z(q,z) \le \delta$.  Then the Lipschitz property of $\Theta_2$ gives 
\[
\vert \theta_{2,k}(q)-1\vert = \vert \Theta_2(q)-1\vert \le \vert \theta_2(z) - 1\vert + 2L \delta \le \vert \theta_2(z) - 1\vert + \frac{\eps}{2}. 
\]
Finally, by further shrinking $\delta$ if necessary, we can ensure that $\vert \theta_2(z) - 1\vert \le \frac{\eps}{2}$ 
and claim (iii) follows. Properties (vi), (vii), and (viii) are proved similarly.
\end{proof}

We also record the following properties of the gradients, which exist almost-everywhere on $M_k$.  In the following statement, all the inequalities are understood to hold at all points where the gradients exist. 

\begin{prop}
\label{grad-estimate} 
The following properties hold: 
\begin{itemize}
\item[(i)] For every $\eps > 0$ there is a $\delta > 0$ such that there is a non-negative Lipschitz function $\ell$ defined on $N_\delta(M)$ with $\ell \le 3\eps$ on $M - A_{2,3}$ such that for all  $k$ we have $\vert \grad \theta_{1,k}\vert \le \ell + \eps$ on $M_k\cap N_\delta(M)$. 
\item[(ii)] For every $\eps > 0$ there is a $\delta > 0$ such that there is a non-negative Lipschitz function $\ell$ defined on $N_\delta(M)$ with $\ell \le 3\eps$ on $A_{3,5} \cup (M-A_{2,6})$ such that for all  $k$ we have $\vert \grad \theta_{2,k}\vert \le \ell + \eps$ on $M_k\cap N$
\item[(iii)] For every $\eps > 0$ there is a $\delta > 0$ such that there is a non-negative Lipschitz function $\ell$ defined on $N_\delta(M)$ with $\ell \le 3\eps$ on $M-A_{5,6}$ such that for all  $k$ we have $\vert \grad \theta_{3,k}\vert \le \ell + \eps$ on $M_k\cap N$
\item[(iv)] For every $\eps > 0$ there is a $\delta > 0$ such that there is a non-negative Lipschitz function $\ell$ defined on $N_\delta(M)$ with $\ell \le \vert \grad f_2\vert + 3 \eps$ on $M$ such that for all $k$ we have $\vert \grad f_{2,k}\vert \le \ell + \eps$ on $M_k\cap N_\delta(M)$. 
\end{itemize}
\end{prop}

\begin{proof}
We prove property (iv). Properties (i)-(iii) are proved similarly.  Consider the Lipschitz extension $F_2$ of $f_2$ constructed by Proposition \ref{improved-extension}.  It has the property that 
\begin{align*}
\lim_{\delta \to 0} \sup \left\{\frac{\vert F_2(q_1) - F_2(q_2)\vert}{d_Z(q_1,q_2)} : q_1,q_2\in B_\delta(x) \right\} &= \lip(F_2,x,Z) \\
&= \lip(f_2,x,M) = \vert \grad^M f_2(x)\vert
\end{align*}
for all $x\in M$.   

We claim that this limit is uniform in $x$, i.e., for every $\eps > 0$ there is a $\delta > 0$ so that 
\[
\sup \left\{\frac{\vert F_2(q_1) - F_2(q_2)\vert}{d_Z(q_1,q_2)} : q_1,q_2\in B_\delta(x) \right\} \le \vert \grad^M f_2(x)\vert + \eps
\]
holds for all $x\in M$. 
If not, then for some $\eps > 0$ there are $\delta_k\to 0$ and $x_k\in M$ such that 
\[
\sup \left\{\frac{\vert F_2(q_1) - F_2(q_2)\vert}{d_Z(q_1,q_2)} : q_1,q_2\in B_{\delta_k}(x_k) \right\} \ge \vert \grad^M f_2(x_k)\vert + \eps. 
 \]
By the compactness of $M$, we can suppose that $x_k \to x$ and by construction there is an $\delta > 0$ so that 
\[
\sup \left\{\frac{\vert F_2(q_1) - F_2(q_2)\vert}{d_Z(q_1,q_2)} : q_1,q_2\in B_{\delta}(x) \right\} \le \vert \grad^M f_2(x)\vert + \frac{\eps}{2}. 
\]
Since $B_{\delta_k}(x_k) \subset B_\delta(x)$ for large $k$ and $\vert \grad^M f_2(x_k)\vert \to \vert \grad^M f_2(x)\vert$, this is a contradiction. Hence the limit is indeed uniform. 

Now fix $\eps > 0$ and select $\delta > 0$ so that
\[
\sup \left\{\frac{\vert F_2(q_1) - F_2(q_2)\vert}{d_Z(q_1,q_2)} : q_1,q_2\in B_{2 \sqrt\delta}(x) \right\} \le \vert \grad^M f_2(x)\vert + \eps 
\]
for all $x\in M$.  Choose a finite $\delta/2$ net of points $\{x_i\}$ in $M$.   Let $Q = \sup_M \vert \grad f_2\vert$.  Then for each $i$ define 
\[
\ell_i(z) = \vert \grad f_2(x_i)\vert + \frac{Q}{\sqrt\delta} d_Z(z,x_i) + \eps. 
\]
Finally set $\ell = \min\{\ell_i\}$. Then it is clear that $\ell$ is a Lipschitz function on $Z$.   Now suppose that $q\in M_k \cap N_{\delta/2}(M)$.  By construction $q\in B_{\delta/2}(x)$ for some $x\in M$ and so $q \in B_{\delta}(x_i)$ for some $i$. Suppose that $\ell(q) = \ell_m(q)$. Then we have 
\[
\vert \grad f_2(x_m)\vert + \frac{Q}{\sqrt \delta} d_Z(q,x_m) \le \vert \grad f_2(x_i)\vert + \frac{Q}{\sqrt \delta} d_Z(q,x_i) \le \vert \grad f_2(x_i)\vert + Q \sqrt{\delta}. 
\] 
It follows that 
\[
Q d_Z(q,x_m) \le (Q + Q \sqrt{\delta})\sqrt{\delta} 
\]
and so 
\[
d_Z(q,x_m) \le \sqrt \delta + \delta < 2\sqrt{\delta}. 
\]
Thus we conclude that 
\begin{align*}
\vert \grad^{M_k} f_{2,k}(q)\vert &\le \sup \left\{\frac{\vert F_2(q_1) - F_2(q_2)\vert}{d_Z(q_1,q_2)} : q_1,q_2\in B_{2 \sqrt\delta}(x_m) \right\}\\
& \le \vert \grad^M f_2(x_m)\vert + \eps\le \ell_m(z) = \ell(z). 
\end{align*}
This demonstrates that $\vert \grad^{M_k} f_{2,k}\vert \le \ell$ in $N_{\delta/2}(M)$. 

Finally, it remains to show that $\ell \le \vert \grad^M f_2\vert + \eps$ on $M$. So choose any point $x\in M$. By construction, there is a point $x_i$ with $d(x,x_i) < \delta/2$.  Assuming $\delta$ is small enough, we will thus have 
\begin{align*}
\ell(x) \le \ell_i(x) = \vert \grad f_2(x_i)\vert + \frac{Q}{\sqrt{\delta}} d_Z(x,x_i) +  \eps &\le \vert \grad f_2(x)\vert + Q \sqrt{\delta} + 2\eps \\
&\le \vert \grad f_2(x)\vert + 3\eps,
\end{align*}
as needed. 
\end{proof}

\subsection{Smooth Approximation} The Lipschitz functions $h_k$ cannot be used directly in the $\mu$-bubble argument, since we need to employ the stability inequality on the minimizers. Hence we next apply a small smoothing procedure to $h_k$ to obtain our actual prescription functions.

\begin{prop}
\label{tilde-u-property}
There are smooth approximations $\tilde u_{j,k}$  to $u_{j,k}$ on $M_k$ for $j=1,3$ such that 
\[
\sup_{M_k} \vert u_{j,k} - \tilde u_{j,k}\vert \to 0
\]
and for each $q\in M_k$ we have 
\[
\vert \grad \tilde u_{j,k}(q)\vert \le \eta_k + \operatorname*{ess\, sup}_{z\in B_{M_k}(q,\eta_k)} \vert \grad u_{j,k}(z)\vert
\]
with $\eta_k \to 0$. We can further ensure that $\{\tilde u_{1,k} = \delta_k\}$ and $\{\tilde u_{3,k} = \delta_k\}$ are smooth surfaces and that $E_k := \{\tilde u_{1,k} \ge \delta_k\} \cap \{\tilde u_{3,k}\ge \delta_k\} \subset D_k$ and 
$
\vol_{g_k}(D_k - E_k) \to 0. 
$
\end{prop}

\begin{proof}
Choose $\eta_k < \delta_k/10 \to 0$ to be specified later.  Standard approximation results imply that $u_{j,k}$ admits a smooth approximation $w_{j,k}$ satisfying 
\begin{gather*} 
\sup_{M_k} \vert w_{j,k} - u_{j,k}\vert < \eta_k,\\
\vert \grad w_{j,k}(q)\vert \le \eta_k + \operatorname*{ess\, sup}_{z\in B_{M_k}(q,\eta_k)} \vert \grad u_{j,k}(z)\vert, \quad \text{ for all } q\in M. 
\end{gather*}
Since $w_{j,k}$ is smooth, by the regular value theorem we can find some $\eta_k < a_k < 2\eta_k$ so that $\delta_k + a_k$ is a regular value of $w_{j,k}$ for $j=1,3$.  Then we set $\tilde u_{j,k} = w_{j,k} - a_k$.  We have 
\[
\tilde u_{j,k} = w_{j,k} - a_k \le u_{j,k} + \eta_k - a_k \le u_{j,k} 
\]
and so $\{\tilde u_{j,k} \ge \delta_k\} \subset \{u_{j,k} \ge \delta_k\}$. This implies that $E_k \subset D_k$. On the other hand, we also have 
\[
\tilde u_{j,k} = w_{j,k}-a_k \ge u_{j,k} - \eta_k - a_k \ge u_{j,k}-3\eta_k
\]
and so $E_k \supset \{u_{1,k} \ge \delta_k - 3\eta_k\}  \cap  \{u_{3,k} \ge \delta_k - 3\eta_k\}$.  Since $u_{j,k}$ are Lipschitz, we can suppose that $\eta_k$ is chosen small enough that 
\[
\vol_{g_k}(D_k - (\{u_{1,k} \ge \delta_k - 3\eta_k\}  \cap  \{u_{3,k} \ge \delta_k - 3\eta_k\})) \to 0. 
\]
It then follows that $\vol_{g_k}(D_k-E_k)\to 0$ as well. 
\end{proof}

We likewise choose smooth approximations $\tilde \theta_{i,k}$ to $\theta_{i,k}$ satisfying $\tilde \theta_{i,k}\ge 0$ and 
\[
\sup_{M_k} \vert \theta_{i,k} - \tilde \theta_{i,k}\vert \to 0
\]
and so that for each $q\in M_k$ one has 
\[
\vert \grad \tilde \theta_{i,k}(q)\vert \le \eta_k + \operatorname*{ess\, sup}_{z\in B_{M_k}(q,\eta_k)} \vert \grad \theta_{i,k}(z)\vert
\]
with $\eta_k\to 0$. 
Finally, we take a smooth approximation to $f_{2,k}$. 
Namely, we choose smooth functions $\tilde f_{2,k}$ on $M_k$ satisfying 
\[
\sup_{M_k} \vert \tilde f_{2,k} - f_{2,k}\vert \to 0 
\]
and  so that for each $q\in M_k$ one has 
\[
\vert \grad \tilde f_{2,k}(q)\vert \le \eta_k + \operatorname*{ess\, sup}_{z\in B_{M_k}(q,\eta_k)} \vert \grad f_{2,k}(z)\vert 
\]
with $\eta_k\to 0$.

Define 
\[
\tilde h_k = \frac{\tilde \theta_{1,k}}{\tilde u_{1,k}-\delta_k} + \tilde f_{2,k}\tilde \theta_{2,k} - \frac{\tilde \theta_{3,k}}{\tilde u_{3,k}-\delta_k}.
\]
Note that 
\begin{equation}
\label{eq1}
\sup_{M_k \cap \{U_1\ge \eta\} \cap \{U_3\ge \eta\}} \vert \tilde h_k - h_k\vert \to 0 
\end{equation}
for every fixed $\eta>0$. Indeed this follows from the uniform approximation property and the fact that the functions $\tilde \theta_{i,k}$ and $\tilde f_{2,k}$ are bounded and that the functions $\tilde u_{j,k}$ are bounded below away from $\delta_k$ on this set for any fixed $\eta > 0$ and sufficiently large $k$.

\section{The Approximate Problems} \label{sec: approx}

Define $\Omega_{k,0} = B_{M_k}(p_k,r_4)$. Then for any sufficiently small $\eta > 0$ and sufficiently large $k$, the set $\Omega_{k,0}$ contains the neighborhood $E_k\cap \{\tilde u_{1,k} \le \eta\}$ of $\bd_+ E_k = \{\tilde u_{1,k}=\delta_k\}$ and is disjoint from the neighborhood $E_k\cap \{\tilde u_{3,k}\le \eta\}$ of $\bd_- E_k = \{\tilde u_{3,k} = \delta_k\}$.  Indeed, this follows from Proposition \ref{delta-choice}, Proposition \ref{listofproperties} (iii) and (iv), together with the uniform approximation property of $\tilde u_{j,k}$. 

\begin{prop}
For any fixed small $\eta > 0$, we have $\tilde h_k > 0$ on $E_k \cap \{\tilde u_{1,k} \le \eta\}$. We further have 
$
\tilde h_k \to \infty 
$
at $\bd_+ E_k$. 
\end{prop}

\begin{proof}
Fix a small $\eta>0$ and note that $N_k = E_k\cap \{\tilde u_{1,k} \le \eta\}$ is a neighborhood of $\bd_+ E_k$ in $E_k$.  By the uniform approximation property and Proposition \ref{listofproperties} (iii), we have $N_k \subset B_{M_k}(p_k,r_2)$.  Hence by Proposition \ref{listofproperties} (i) and (iv) and the uniform approximation property, we have $\tilde \theta_{1,k}\ge c > 0$ on $N_k$ and $\tilde u_{3,k} \ge c > 0$ on $N_k$.  Finally, the functions $\tilde \theta_{2,k}$, $\tilde f_{2,k}$, and $\tilde \theta_{3,k}$ are all uniformly bounded on $N_k$. Hence we have 
\begin{align*}
 \tilde h_k &= \frac{\tilde \theta_{1,k}}{\tilde u_{1,k}-\delta_k} + \tilde f_{2,k}\tilde \theta_{2,k} - \frac{\tilde \theta_{3,k}}{\tilde u_{3,k}-\delta_k}\\
 &\ge \frac{c}{\tilde u_{1,k} - \delta_k} - C 
\end{align*}
on $N_k$ for a uniform constant $C$. Thus $\tilde h_k > 0$ on $N_k$ provided $\eta$ is small enough, and $\tilde h_k \to \infty$ at $\bd_+ E_k$.  
\end{proof} 

\begin{prop}
For any fixed small $\eta > 0$, we have $\tilde h_k < 0$ on $E_k \cap \{\tilde u_{3,k}\le \eta\}$. We further have $\tilde h_k \to -\infty$ at $\bd_-E_k$. 
\end{prop}

\begin{proof}
The proof is essentially identical to that of the previous proposition. 
\end{proof}

We now have a well-posed $\mu$-bubble problem for $\mathcal A^{\tilde h_k}$ on $E_k$ using $\Omega_{k,0}$ as the reference region. It follows that we can obtain a minimizing $\mu$-bubble $\Omega_k$.  
Next, we want to show that these minimizers will converge to $\Omega_0$ as $k$ goes to infinity.  The first step is to establish uniform energy and area bounds. 

\begin{prop}
The energies $\mathcal A^{\tilde h_k}(\Omega_k)$ are uniformly bounded with  
\[
\limsup \mathcal A^{\tilde h_k}(\Omega_k) \le \mathcal A^h(\Omega_0). 
\] 
\end{prop}

\begin{proof}
It suffices to use the reference region $\Omega_{0,k}$ as a competitor and note that 
\[
\mathcal A^{\tilde h_k}(\Omega_{0,k}) = \area_{g_k}(\bd \Omega_{0,k}) \to \area_g(\bd \Omega_0) = \mathcal A^h(\Omega_0),
\]
as needed. 
\end{proof}

\begin{prop}
\label{sign-near-boundary}
The areas $\area_{g_k}(\bd \Omega_k)$ are uniformly bounded. 
\end{prop}

\begin{proof}
By the previous proposition, it suffices to show that the term 
\[
\int (\chi_{\Omega_k} - \chi_{\Omega_{0,k}}) \tilde h_k \,dv_k  
\]

is uniformly bounded above. Fix a small $\eta > 0$ so that $\Omega_{k,0}$ contains $E_k \cap \{\tilde u_{1,k}\le \eta\}$ and is disjoint from $E_k \cap \{\tilde u_{3,k}\le \eta\}$ and $\tilde h_k > 0$ on $E_k \cap \{\tilde u_{1,k}\le \eta\}$ and $\tilde h_k < 0$ on $E_k \cap \{\tilde u_{3,k}\le \eta\}$.  Then we have 
\[
(\chi_{\Omega_k} - \chi_{\Omega_{0,k}})\tilde h_k\, dv_k \le 0
\]
on $E_k \cap (\{\tilde u_{1,k}\le \eta\} \cup \{\tilde u_{3,k} \le \eta\})$.  Moreover, the functions $\tilde h_k$ are uniformly bounded independent of $k$ on the sets $E_k \cap (\{\tilde u_{1,k}\ge \eta\} \cap \{\tilde u_{3,k} \ge \eta\})$.  The result now follows. 
\end{proof}

Since the boundary mass is uniformly bounded, we can now apply Proposition \ref{compactness} to find a Caccioppoli set $\Omega\subset M$ such that $(\varphi_k)_\sharp\ll \Omega_k\rr$ converges $\vf$ in $Z$ to $\varphi_\sharp \ll \Omega\rr$. We want to show that $\mathcal A^h(\Omega) \le \mathcal A^h(\Omega_0)$ which then implies that $\Omega = \Omega_0$ since $\Omega_0$ is the unique minimizer. Convergence as currents implies that 
\[
\M_g(\ll \bd \Omega\rr) \le \liminf \area_{g_k}(\bd \Omega_k). 
\]
Fix some $\eta > 0$. The sets 
\[
F_{k,\eta} = M_k \cap \{U_1 \ge  \eta\} \cap \{U_3\ge  \eta\}
\]
 are compactly contained in $E_k$ for large $k$ and converge $\vf$ to 
\[
F_\eta = M \cap \{U_1 \ge   \eta\} \cap \{U_3\ge   \eta\}
\]
for almost every $\eta$. 

Since the functions $h_k$ are bounded and restrictions of a common Lipschitz function on $\{U_1\ge  \eta\} \cap \{U_3\ge \eta\}$, the current convergence $\Omega_k \to \Omega$ and $\Omega_{k,0}\to \Omega_0$ implies that 
\[
\int_{F_{k,\eta}} (\chi_{\Omega_k}-\chi_{\Omega_{k,0}}) h_k\, dv_k \to \int_{F_\eta}(\chi_\Omega - \chi_{\Omega_0})h\, dv. 
\]
Indeed, consider $T_k = (\varphi_k)_\sharp \ll \Omega_k \rr$ and $S_k = (\varphi_k)_\sharp \ll \Omega_{k,0}\rr$ and $T = \varphi_\sharp \ll \Omega \rr$ and $S = \varphi_\sharp \ll \Omega_0\rr$.  Then we have $T_k \to T$ and $S_k\to S$. Moreover, we also have the  corresponding convergence of the mass measures. 

Let $W = \{U_1 \ge \eta\} \cap \{U_3\ge \eta\}$, 
where $\eta$ is chosen so that $T_k\llcorner W$, $T\llcorner W$, $S_k\llcorner W$, and $S\llcorner W$ are all still integral currents.  
The functions $h_k$ satisfy 
\[
h_k = \frac{\Theta_1}{U_1-\delta_k} + F_2\Theta_2 - \frac{\Theta_3}{U_3-\delta_k}
\]
on $E_k$. 
Define the Lipschitz functions  
\begin{gather*}
G_k = \frac{\Theta_1}{U_1-\delta_k} + F_2\Theta_2 - \frac{\Theta_3}{U_3-\delta_k},\\
G = \frac{\Theta_1}{U_1} + F_2\Theta_2 - \frac{\Theta_3}{U_3}
\end{gather*}
on $W$.   We can extend $G$ to a Lipschitz function on all of $Z$. Then we have 
\begin{gather*}
\int_{F_{k,\eta}} (\chi_{\Omega_k}-\chi_{\Omega_{k,0}}) G\, dv_k = \| T_k\llcorner W\| (G)- \| S_k\llcorner W\| (G),\\
\int_{F_{\eta}} (\chi_{\Omega}-\chi_{\Omega_0}) G\, dv_k = \| T\llcorner W\| (G)- \| S\llcorner W\| (G).
\end{gather*}
Since $\|T_k\llcorner W\|\to \|T\llcorner W\|$ and $\|S_k \llcorner W\|  \to \|S \llcorner W\|$, it follows that 
\[
\int_{F_{k,\eta}} (\chi_{\Omega_k}-\chi_{\Omega_{k,0}}) G\, dv_k \to \int_{F_{\eta}} (\chi_{\Omega}-\chi_{\Omega_0}) G\, dv_k.
\]
Since $G_k \to G$ uniformly on $W$ and the restriction of $G$ to $F_\eta$ is $h$, we get that 
\[
\int_{F_{k,\eta}} (\chi_{\Omega_k}-\chi_{\Omega_{k,0}}) h_k\, dv_k \to \int_{F_\eta}(\chi_\Omega - \chi_{\Omega_0})h\, dv,
\]
as claimed. 

Now using \eqref{eq1}, we get 
\[
\int_{F_{k,\eta}} (\chi_{\Omega_k}-\chi_{\Omega_{k,0}}) \tilde h_k\, dv_k \to \int_{F_\eta}(\chi_\Omega - \chi_{\Omega_0})h\, dv
\]
for the smoothed functions as well. Then, as in the proof of Proposition \ref{sign-near-boundary},  the sign of $\tilde h_k$ near $\bd E_k$ implies that 
\begin{align*}
    -\int_{M_k}  (\chi_{\Omega_k} - \chi_{\Omega_{k,0}}) \tilde h_k\, dv_k &\ge -\int_{F_{k,\eta}}  (\chi_{\Omega_k}-\chi_{\Omega_{k,0}}) \tilde h_k\, dv_k.
\end{align*}
Thus we have 
\begin{align*}
    \mathcal A^h(\Omega_0) \ge \limsup \mathcal A^{\tilde h_k}(\Omega_k) &= \limsup\left[\area_{g_k}(\bd \Omega_k) -\int_{M_k}  (\chi_{\Omega_k} - \chi_{\Omega_{k,0}}) \tilde h_k\, dv_k\right]\\
    &\ge \limsup\left[\area_{g_k}(\bd \Omega_k) - \int_{F_{k,\eta}}  (\chi_{\Omega_k}-\chi_{\Omega_{k,0}}) \tilde h_k\, dv_k\right]\\
    &\ge \M(\ll \bd \Omega\rr) - \int_{F_\eta} (\chi_\Omega - \chi_{\Omega_0})h\, dv.   
\end{align*}
Finally, we can now let $\eta\to 0$ and use monotone convergence to get 
\[
\mathcal A^h(\Omega) \le \mathcal A^h(\Omega_0)
\]
which implies $\Omega = \Omega_0$.

\begin{prop}
We have $\area_{g_k}(\bd \Omega_k) \to \area_g(\bd \Omega_0)$. 
\end{prop} 

\begin{proof}
We have already seen that 
\[
\mathcal A^h(\Omega_0) \ge   \area_{g_k}(\bd \Omega_k) -   \int_{F_{k,\eta}} (\chi_{\Omega_k} - \chi_{\Omega_{k,0}}) \tilde h_k\, dv_k
\]
for almost every $\eta > 0$.  Fix such an $\eta$.  
Taking the $\limsup$ in $k$ and using $\Omega = \Omega_0$, this implies 
\[
\area_g(\bd \Omega_0) = \mathcal A^h(\Omega_0) \ge \limsup \area_{g_k}(\bd \Omega_k).
\]
Since the opposite inequality 
\[
\area_g(\bd \Omega_0) \le \liminf \area_{g_k}(\bd \Omega_k) 
\] 
automatically holds, the result follows. 
\end{proof}

\section{Stability Inequalities}
\label{sec: contra}

Finally, we use the above convergence to compare the stability inequalities on $\Sigma_k = \bd \Omega_k$ and $\Sigma = \bd \Omega_0$.  This will ultimately lead to a contradiction and complete the proof of the main theorem. 

\begin{prop}
There is a connected component $\Gamma_k$ of $\Sigma_k$ which satisfies $\|\Gamma_k\| \to \|\Sigma\|$ as measures on $Z$. 
\end{prop}

\begin{proof}
According to Proposition \ref{compactnessII}, given any sequence $\Lambda_k$ of connected components of $\Sigma_k$, after passing to a subsequence we have either $\|\Lambda_k\| \to 0$ or $\|\Lambda_k\| \to \|\Sigma\|$.  The remainder of the argument is now exactly as in \cite[Proposition 42]{mazurowski2026scalar} (using the mass measures in place of varifolds). 
\end{proof} 

Recall \eqref{key-inequality} says that 
\[
\int_\Sigma \frac 3 4 h^2 - \vert \grad^M h\vert\, da \ge 4\pi. 
\]
On the other hand, the stability inequality on $\Gamma_k$ gives 
\[
\int_{\Gamma_k} \frac{R_{g_k}}{2} + \frac{\| \mathring A\|^2}{2} + \frac 3 4 \tilde h_k^2 + \nu_k(\tilde h_k) \,da_k \le 4\pi. 
\]
Since $R_{g_k} \ge 0$ and $\|\mathring A\|^2\ge 0$ and $\nu_k(\tilde h_k) \ge -\vert \grad^{M_k} \tilde h_k\vert$, it follows that
\[
\int_{\Gamma_k} \frac 3 4 \tilde h_k^2 - \vert \grad^{M_k} \tilde h_k\vert\, da_k \le 4\pi. 
\] 
Hence to obtain a contradiction and complete the proof of Theorem \ref{theorem-main}, it is enough to show that 
\[
\liminf \int_{\Gamma_k} \frac 3 4 \tilde h_k^2 - \vert \grad^{M_k} \tilde h_k\vert\, da_k \ge \int_{\Sigma} \frac 3 4 h^2 - \vert \grad^M h\vert\, da. 
\]
We now seek to establish this inequality. 

First, we claim that for every fixed small $\eta > 0$ we have 
\begin{equation}
\label{eq20}
\int_{\Gamma_k \cap \{\delta_k \le \tilde u_{j,k} \le \eta\}} \frac 3 4 \tilde h_k^2 - \vert \grad^{M_k}\tilde h_k\vert\, da_k \ge 0
\end{equation}
for $j = 1,3$. 
By definition 
\[
\tilde h_k = \frac{\tilde \theta_{1,k}}{\tilde u_{1,k}-\delta_k} + \tilde f_{2,k}\tilde \theta_{2,k} - \frac{\tilde \theta_{3,k}}{\tilde u_{3,k}-\delta_k}
\]
and so 
\[
\grad^{M_k} \tilde h_k = \tilde \theta_{1,k} \grad \tilde f_{1,k} + \tilde f_{1,k} \grad \tilde \theta_{1,k} + \tilde \theta_{2,k} \grad \tilde f_{2,k} + \tilde f_{2,k} \grad \tilde \theta_{2,k} + \tilde \theta_{3,k} \grad \tilde f_{3,k} + \tilde f_{3,k} \grad \tilde \theta_{3,k}
\]
where we have set 
\[
\tilde f_{j,k} = \frac{1}{\tilde u_{j,k} - \delta_k}
\]
for $j=1,3$. 

Now we focus on $j=1$. By construction, we have $\lip(U_1) \le a_0$ and so we can suppose $\lip (\tilde u_{1,k}) \le 2a_0$.  Since 
\[
\vert \grad \tilde f_{1,k}\vert = \frac{\vert \grad \tilde u_{1,k}\vert}{(\tilde u_{j,k}-\delta_k)^2} 
\]
it follows that 
\[
2a_0 \tilde f_{1,k}^2 - \vert \grad \tilde f_{1,k}\vert \ge 0.
\]
By Proposition \ref{listofproperties}, we have $\tilde \theta_{1,k} \ge c > 0$ on $\{\delta_k \le \tilde u_{1,k} \le \eta\}$ for sufficiently small $\eta$.  We can write 
\[
\frac 3 4 \tilde h_k^2 - \vert \grad^{M_k} \tilde h_k\vert = \frac 3 4 (\tilde \theta_{1,k})^2 \tilde f_{1,k}^2 - \tilde\theta_{1,k} \vert \grad \tilde f_{1,k}\vert + E 
\]
Moreover, by Proposition \ref{listofproperties}, we have 
\[
\vert E\vert \le C(1+ \tilde f_{1,k})
\]
for a constant $C$ that does not depend on $k$.   Since we can arrange that $\tilde f_{1,k}$ is arbitrarily large on $\{\delta_k \le \tilde u_{1,k} \le \eta\}$ the claim \eqref{eq20} now follows provided we select 
\[
2 a_0 < \frac 3 4 c^2. 
\]
The corresponding claim for $j=3$ is proved analogously.

Let $\Gamma_{k,\eta} = \Gamma_k\cap \{\tilde u_{1,k} \ge \eta\} \cap \{\tilde u_{3,k}\ge \eta\}$.  Now to get a contradiction it suffices to show that 
\[
\liminf \int_{\Gamma_{k,\eta}} \frac 3 4 \tilde h_k^2 - \vert \grad^{M_k} \tilde h_k\vert\, da_k \ge \int_{\Sigma} \frac 3 4 h^2 - \vert \grad^M h\vert\, da. 
\]
First, we show that 
\[
\liminf \int_{\Gamma_{k,\eta}} \frac 3 4 \tilde h_k^2 \, da_k \ge \int_{\Sigma} \frac 3 4 h^2\, da. 
\]
Note that 
\[
\| \Gamma_{k,\eta} \| \to \|\Sigma\|. 
\]
Moreover, by the uniform approximation property, we can replace $\tilde h_k$ by $h_k$. Then, arguing with the functions $G_k$ and $G$ as in the proof of Proposition \ref{sign-near-boundary}, we have 
\[
\int_{\Gamma_{k,\eta}} \frac 3 4 h_k^2 \, da_k \to \int_{\Sigma} \frac 3 4 h^2\, da,
\]
as needed.

It remains to show that 
\[
\limsup \int_{\Gamma_{k,\eta}} \vert \grad^{M_k} \tilde h_k\vert\, da_k \le \int_\Sigma \vert \grad^M h\vert\, da. 
\]
Fix some $\eps > 0$. Choose a small neighborhood $N_\delta(M)$ in $Z$ depending on $\eps$.  We can suppose $\delta$ is chosen so that 
\[
\tilde \Gamma_k = \Gamma_k \llcorner N_\delta(M)
\]
is an integral current for all $k$. 
Then we still have the convergence of the mass measures 
\[
\|\tilde \Gamma_k\| \to \|\Sigma\|
\]
in $Z$. In particular, we have $\|\Gamma_k - \tilde \Gamma_k\| \to 0$.  Again, by the approximation property, we can replace $\vert \grad^{M_k}\tilde h_k\vert$ by $\vert \grad^{M_k} h_k\vert$.  Near $\Sigma$ we have 
\[
\grad^M h = \grad f_{2}. 
\]
We also have
\[
\grad^{M_k} h_k =  \theta_{1,k} \grad  f_{1,k} +  f_{1,k} \grad  \theta_{1,k} +  \theta_{2,k} \grad  f_{2,k} +  f_{2,k} \grad  \theta_{2,k} +  \theta_{3,k} \grad  f_{3,k} +  f_{3,k} \grad  \theta_{3,k}
\]
almost-everywhere. In particular, we have 
\[
\vert \grad^{M_k} h_k\vert \le \vert \grad f_{2,k}\vert + C \theta_{1,k} + C \vert \grad \theta_{1,k}\vert + C \vert \grad \theta_{2,k}\vert + C \theta_{3,k} + C \vert \grad \theta_{3,k}\vert
\]
almost-everywhere in $N_\delta(M)$. Here $C$ is a uniform constant. 
Now using Proposition \ref{grad-estimate}, it follows that there is a Lipschitz function $\ell$ on $N_\delta(M)$ satisfying $\ell \le \vert \grad f_2\vert + C\eps$ on $\Sigma$ with the property that 
\[
\vert \grad^{M_k} h_k\vert \le \ell + C\eps
\]
everywhere on $\tilde \Gamma_k$. Thus we obtain 
\begin{align*}
\limsup \int_{\Gamma_{k,\eta}} \vert \grad^{M_k} \tilde h_k\vert\, da_k &= \limsup \int_{\Gamma_{k,\eta}} \vert \grad^{M_k}  h_k\vert\, da_k\\
&\le \limsup \int_{\Gamma_k \cap N_\delta(M)} \ell + C\eps \, da_k\\
&= \int_\Sigma \ell\, da + C\eps \le  \int_\Sigma \vert \grad^M h\vert\, da + C\eps. 
\end{align*} 
The claim now follows since $\eps$ was arbitrary. This completes the proof.

\bibliographystyle{plain}
\bibliography{references}

@article{sormani2011intrinsic,
  title = {The intrinsic flat distance between {R}iemannian manifolds and other integral current spaces},
  author = {Sormani, Christina and Wenger, Stefan},
  journal = {Journal of Differential Geometry},
  volume = {87},
  number = {1},
  pages = {117--199},
  year = {2011},
  publisher = {Lehigh University},
}

@article{jauregui2021lower,
  title = {Lower semicontinuity of {ADM} mass under intrinsic flat convergence},
  author = {Jauregui, Jeffrey L and Lee, Dan A},
  journal = {Calculus of Variations and Partial Differential Equations},
  volume = {60},
  number = {5},
  pages = {193},
  year = {2021},
  publisher = {Springer},
}

@article{ambrosio2000currents,
  author = {Ambrosio, Luigi and Kirchheim, Bernd},
  title = {Currents in metric spaces},
  journal = {Acta Mathematica},
  year = {2000},
  volume = {185},
  number = {1},
  pages = {1--80},
  publisher = {Springer Netherlands, Dordrecht},
}

@article{gromov2019four,
  title={Four lectures on scalar curvature},
  author={Gromov, Misha},
  journal={arXiv preprint arXiv:1908.10612},
  year={2019}
}

@article{gromov2014dirac,
  title={{D}irac and {P}lateau billiards in domains with corners},
  author={Gromov, Misha},
  journal={Central European Journal of Mathematics},
  volume={12},
  number={8},
  pages={1109--1156},
  year={2014},
  publisher={Springer}
}

@article{lee2026metric,
  title={Metric limits of manifolds with positive scalar curvature},
  author={Lee, Man-Chun and Topping, Peter M},
  journal={American Journal of Mathematics},
  volume={148},
  number={4},
  pages={901--914},
  year={2026},
  publisher={Johns Hopkins University Press}
}

@article{bamler2016ricci,
  title={A {R}icci flow proof of a result by {G}romov on lower bounds for scalar curvature},
  author={Bamler, Richard H},
  journal={Mathematical Research Letters},
  volume={23},
  number={2},
  pages={325--337},
  year={2016},
  publisher={International Press of Boston, Inc. Somerville, MA 02143, USA}
}

@article{mazurowski2026quantification,
  title={Quantification of ${C}^0$ Convergence in Dimension Three},
  author={Mazurowski, Liam and Yao, Xuan},
  journal={arXiv preprint arXiv:2604.14087},
  year={2026}
}

@article{krandel2024smooth,
  title={A Smooth Intrinsic Flat Limit of with Negative Curvature},
  author={Krandel, Jared and Sweeney Jr, Paul},
  journal={arXiv preprint arXiv:2406.15332},
  year={2024}
}

@article{mazurowski2026scalar,
  title={Scalar Curvature Lower Bounds and Convergence in Measure},
  author={Mazurowski, Liam and Yao, Xuan},
  journal={arXiv preprint arXiv:2609.34141},
  year={2026}
}

@article{sormani2023conjectures,
  title={Conjectures on convergence and scalar curvature},
  author={Sormani, Christina and others},
  journal={Perspectives in scalar curvature},
  volume={2},
  pages={645--722},
  year={2023},
  publisher={World Scientific}
}

@article{allen2024volume,
  title={Volume above distance below},
  author={Allen, Brian and Perales, Raquel and Sormani, Christina},
  journal={Journal of Differential Geometry},
  volume={126},
  number={3},
  pages={837--874},
  year={2024},
  publisher={Lehigh University}
}

@article{kazaras2023drawstrings,
  title={Drawstrings and flexibility in the Geroch conjecture},
  author={Kazaras, Demetre and Xu, Kai},
  journal={arXiv preprint arXiv:2309.03756},
  year={2023}
}

@article{allen2025volume,
  title={Volume above distance below with boundary II},
  author={Allen, Brian and Bryden, Edward},
  journal={Annals of Global Analysis and Geometry},
  volume={67},
  number={2},
  pages={12},
  year={2025},
  publisher={Springer}
}

@article{cabrera2020stability,
  title={Stability of graphical tori with almost nonnegative scalar curvature},
  author={Cabrera Pacheco, Armando J and Ketterer, Christian and Perales, Raquel},
  journal={Calculus of Variations and Partial Differential Equations},
  volume={59},
  number={4},
  pages={134},
  year={2020},
  publisher={Springer}
}

@inproceedings{huang2022intrinsic,
  title={Intrinsic flat convergence of points and applications to stability of the positive mass theorem},
  author={Huang, Lan-Hsuan and Lee, Dan A and Perales, Raquel},
  booktitle={Annales Henri Poincar{\'e}},
  volume={23},
  pages={2523--2543},
  year={2022},
  organization={Springer}
}

@article{cabrera2023intrinsic,
  title={Intrinsic flat stability of the positive mass theorem for asymptotically hyperbolic graphical manifolds},
  author={Cabrera Pacheco, Armando J and Graf, Melanie and Perales, Raquel},
  journal={General Relativity and Gravitation},
  volume={55},
  number={11},
  pages={132},
  year={2023},
  publisher={Springer}
}

@article{AllenPerales2025,
  author  = {Allen, Brian and Perales, Raquel},
  title   = {Intrinsic flat stability of manifolds with boundary where
             volume converges and distance is bounded below},
  journal = {Communications in Analysis and Geometry},
  volume  = {33},
  number  = {1},
  pages   = {185--238},
  year    = {2025}
}

@article{McShane1934,
  author  = {McShane, E. J.},
  title   = {Extension of range of functions},
  journal = {Bull. Amer. Math. Soc.},
  volume  = {40},
  number  = {12},
  pages   = {837--842},
  year    = {1934}
}

@article{Portegies2015,
  author  = {Portegies, Jacobus W.},
  title   = {Semicontinuity of eigenvalues under intrinsic flat convergence},
  journal = {Calc. Var. Partial Differential Equations},
  volume  = {54},
  number  = {2},
  pages   = {1725--1766},
  year    = {2015}
}

@article{JaureguiLee2021,
  author  = {Jauregui, Jeffrey L. and Lee, Dan A.},
  title   = {Lower semicontinuity of {ADM} mass under intrinsic flat convergence},
  journal = {Calc. Var. Partial Differential Equations},
  volume  = {60},
  number  = {5},
  note    = {Paper No. 193},
  year    = {2021}
}

@article{JaureguiPeralesPortegies2025,
  author  = {Jauregui, Jeffrey L. and Perales, Raquel and Portegies, Jacobus W.},
  title   = {Semicontinuity of capacity under pointed intrinsic flat convergence},
  journal = {Comm. Anal. Geom.},
  volume  = {33},
  number  = {3},
  pages   = {559--621},
  year    = {2025}
}

@article{DiMarinoGigliPratelli2020,
  author  = {Di Marino, Simone and Gigli, Nicola and Pratelli, Aldo},
  title   = {Global {Lipschitz} extension preserving local constants},
  journal = {Rend. Lincei Mat. Appl.},
  volume  = {31},
  number  = {4},
  pages   = {757--765},
  year    = {2020}
}

@article{Wenger2007,
  author  = {Wenger, Stefan},
  title   = {Flat convergence for integral currents in metric spaces},
  journal = {Calc. Var. Partial Differential Equations},
  volume  = {28},
  number  = {2},
  pages   = {139--160},
  year    = {2007}
}

@article{mazurowski2026measure,
  title={Scalar Curvature Lower Bounds and Convergence in Measure},
  author={Mazurowski, Liam and Yao, Xuan},
  journal={arXiv preprint arXiv:2609.34141},
  year={2026}
}

@article{zhu2021width,
  title={Width estimate and doubly warped product},
  author={Zhu, Jintian},
  journal={Transactions of the American Mathematical Society},
  volume={374},
  number={2},
  pages={1497--1511},
  year={2021}
}

@article{GromovLawson1980,
  author  = {Gromov, Mikhael and Lawson Jr., H. Blaine},
  title   = {The classification of simply connected
             manifolds of positive scalar curvature},
  journal = {Ann. of Math. (2)},
  volume  = {111},
  number  = {3},
  pages   = {423--434},
  year    = {1980},
  doi     = {10.2307/1971103}
}

@phdthesis{Sweeney2024,
  author = {Sweeney, Jr., Paul},
  title  = {Tunnels, Wells, and Scalar Curvature},
  school = {Stony Brook University},
  year   = {2024}
}

@article{LNN2023,
  author  = {Lee, Man-Chun and Naber, Aaron and Neumayer, Robin},
  title   = {$d_p$-convergence and $\epsilon$-regularity theorems
             for entropy and scalar curvature lower bounds},
  journal = {Geom. Topol.},
  volume  = {27},
  number  = {1},
  pages   = {227--350},
  year    = {2023},
  doi     = {10.2140/gt.2023.27.227}
}

@article{Allen2021ConformalTori,
  author  = {Allen, Brian},
  title   = {Almost non-negative scalar curvature on {R}iemannian
             manifolds conformal to tori},
  journal = {The Journal of Geometric Analysis},
  volume  = {31},
  pages   = {11190--11213},
  year    = {2021},
  eprint  = {2010.06008},
  archivePrefix = {arXiv}
}

@article{StufflebeamSweeney2025,
  author  = {Stufflebeam, Hunter and Sweeney, Jr., Paul},
  title   = {Width stability of rotationally symmetric metrics},
  journal = {The Journal of Geometric Analysis},
  volume  = {35},
  pages   = {238},
  year    = {2025},
  doi     = {10.1007/s12220-025-02020-5},
  eprint  = {2409.13646},
  archivePrefix = {arXiv}
}

@article{CabreraPachecoKettererPerales2020,
  author  = {Cabrera Pacheco, Armando J. and Ketterer, Christian and Perales, Raquel},
  title   = {Stability of graphical tori with almost nonnegative scalar curvature},
  journal = {Calculus of Variations and Partial Differential Equations},
  volume  = {59},
  year    = {2020},
  eprint  = {1902.03458},
  archivePrefix = {arXiv}
}

@article{LeeSormani2014,
  author  = {Lee, Dan A. and Sormani, Christina},
  title   = {Stability of the positive mass theorem for rotationally
             symmetric {R}iemannian manifolds},
  journal = {Journal f{\"u}r die reine und angewandte Mathematik},
  volume  = {686},
  pages   = {187--220},
  year    = {2014},
  eprint  = {1104.2657},
  archivePrefix = {arXiv}
}

@article{AllenBrydenKazaras2025,
  author  = {Allen, Brian and Bryden, Edward and Kazaras, Demetre},
  title   = {On the stability of {L}larull's theorem in dimension three},
  journal = {Mathematische Annalen},
  volume  = {392},
  number  = {1},
  pages   = {373--398},
  year    = {2025},
  eprint  = {2305.18567},
  archivePrefix = {arXiv}
}

@article{HirschZhang2024,
  author  = {Hirsch, Sven and Zhang, Yiyue},
  title   = {Stability of {L}larull's theorem in all dimensions},
  journal = {Advances in Mathematics},
  pages   = {109980},
  year    = {2024},
  doi     = {10.1016/j.aim.2024.109980},
  eprint  = {2310.14412},
  archivePrefix = {arXiv}
}
\end{document}